\documentclass[10pt,twoside]{article}
\usepackage[paperwidth=486pt,paperheight=720pt,top=53pt,bottom=52pt,left=48pt,right=48pt,headheight=14pt,headsep=15pt]{geometry}
\usepackage{amsmath,amssymb,amsthm,mathtools,microtype,enumitem,fancyhdr}
\usepackage{cite}
\usepackage[hidelinks]{hyperref}
\numberwithin{equation}{section}
\newtheorem{theorem}{Theorem}[section]
\newtheorem{lemma}[theorem]{Lemma}
\newtheorem{proposition}[theorem]{Proposition}
\newtheorem{corollary}[theorem]{Corollary}
\theoremstyle{remark}
\newtheorem{remark}[theorem]{Remark}
\newtheorem*{auxlemma}{Auxiliary lemma}
\newcommand{\R}{\mathbb R}
\newcommand{\Z}{\mathbb Z}
\newcommand{\Om}{\Omega}
\newcommand{\dd}{\,dx}
\newcommand{\eps}{\varepsilon}
\newcommand{\norm}[1]{\left\|#1\right\|}
\newcommand{\ip}[2]{\langle #1,#2\rangle}
\newcommand{\Span}{\operatorname{span}}
\newcommand{\Div}{\operatorname{div}}
\newcommand{\ad}{\operatorname{ad}}

\newcommand{\D}{\mathcal D}
\newcommand{\wt}{\widetilde}
\newcommand{\wh}{\widehat}
\newcommand{\Hrho}{H_\rho}
\newcommand{\compactin}{\Subset}
\setlist{nosep,leftmargin=*}
\title{\bfseries\large APPROXIMATE MIXING CONTROLLABILITY BY SWITCHING BETWEEN TWO INCOMPRESSIBLE FLOWS ON GENERAL DOMAINS}
\author{\normalsize WEIWEI HU\thanks{Department of Mathematics, University of Georgia, Athens, GA 30602, USA.}}
\date{}
\hypersetup{pdftitle={Approximate Mixing Controllability by Switching between Two Incompressible Flows on General Domains},pdfauthor={Weiwei Hu},pdfsubject={Approximate mixing controllability by two smooth incompressible flows}}
\begin{document}
\maketitle
\begin{abstract}
Switching between steady incompressible flows is a widely used advective mechanism for transport and mixing. We establish sufficient conditions for selecting two reference
velocity fields whose finite switching achieves arbitrarily
accurate mixing. The conditions require each individual transport to converge weakly
in $L^2$ to its invariant projection and the two invariant spaces
to intersect only in constants.   Combining alternating projections with uniform realization by finite transport segments, we obtain a single piecewise-constant protocol with nonnegative amplitudes that mixes every member of a prescribed compact \(L^2\) family within any given tolerance of its spatial average,
measured in the norm of the dual space $(H^1)'$.
We construct pairs satisfying these conditions on every bounded, connected Lipschitz domain in dimensions two and three. Both fields are globally smooth, vanish to all orders on the
complement of the domain, and individually admit infinitely many
smooth first integrals. Explicit cellular examples are presented to illustrate the
mixing design. We also extend the construction to transport by
velocity fields that preserve a prescribed positive weighted
measure and need not be divergence-free. With unrestricted control amplitudes, the protocols can be realized at any prescribed positive terminal time. 
These results provide qualitative design criteria for selecting complementary reference mixers and show that two actuation modes
suffice, the minimal number when each individual mode preserves a nonconstant scalar.

\end{abstract}
\noindent\textbf{Key words.} mixing controllability, incompressible transport, switching control, alternating projections, first integrals, Lie algebra rank condition
\par\smallskip
\noindent\textbf{AMS subject classifications.} 93B05, 35F10, 37A25, 93B27

\section{Introduction}
Alternately activating steady flow fields is a common strategy
for promoting fluid transport and mixing. This raises a basic
design question: how should the reference velocity fields and
their switching protocols be chosen to guarantee arbitrarily
accurate mixing? A key difficulty arises when each field preserves
nonconstant scalar functions. For example, a planar Hamiltonian
field preserves its stream function, and a scalar constant along
its streamlines remains unchanged regardless of the activation
duration or a time-dependent scalar amplitude. Switching, however, changes
the orbit geometry and can expose these preserved components to
another field. We identify sufficient conditions on the reference
fields that make this mechanism effective, providing a mathematical
basis for selecting complementary mixers under limited actuation.

We construct a pair of incompressible velocity fields satisfying
these conditions on every bounded, connected Lipschitz domain
in dimensions two and three. The fields are globally smooth and
vanish to all orders on the complement of the domain. The design
permits individual first integrals. Indeed, each field admits
infinitely many smooth first integrals, while their common
invariant space consists only of constants. For any prescribed
compact $L^2$ family of initial scalars, a single finite switching
protocol achieves arbitrarily accurate mixing uniformly over
the family. The construction accommodates nonconvex domains and
domains with holes without transferring a reference mixer through
a global boundary coordinate map.

The argument separates individual phase mixing from the geometry of common invariants. Each transport approaches the orthogonal projection onto its own invariant space in the weak $L^2$ topology.
Under this assumption, we prove that the common invariant space
consisting only of constants is necessary and sufficient for
mixing compact $L^2$ families by finite switching. The classical
alternating-projection theorem identifies the limiting projection.
A reverse-order choice of transport times approximates each finite
projection product by transport segments, uniformly on the initial
family. The geometric part of the proof constructs fields
satisfying both requirements. In three dimensions, we keep one
field fixed and choose the second as a volume-preserving conjugate,
preserving the individual projection limit while removing
nonconstant common invariants.

Let $\Om\subset\R^d$, $d\in\{2,3\}$, be bounded, connected, and Lipschitz. For two spatial fields $w_1,w_2$, consider
\begin{equation}\label{eq:transport}
\partial_t\theta+(u_1(t)w_1+u_2(t)w_2)\cdot\nabla \theta=0,\qquad \theta(0)=f.
\end{equation}
The fields are divergence-free and tangent to the boundary. Their Lipschitz flows preserve the domain and volume, so the solution is composition with the inverse controlled flow. Write
\begin{equation}\label{eq:mean-space}
\bar f=\frac1{|\Om|}\int_\Om f\dd,\qquad X=(H^1(\Om))'.
\end{equation}
We measure mixing by the distance to the spatial average in $X$. We use $\theta$ for advected mixing scalars and $g$ for transported densities. We use $\mathcal K$ and $\mathcal A$ for compact families of initial scalars and densities, respectively, and $\mathcal I_i$ for invariant subspaces. The terminal time is $T$ and orbit periods are denoted by $\mathcal T$, with indices indicating the field. 
Since pure transport preserves every $L^p$ norm, mixing is  sought in this weaker norm rather than by strong $L^2$ convergence.

\subsection{Main results}
\begin{theorem}[Uniform mixing on compact families]\label{thm:main}
On every bounded, connected Lipschitz domain $\Om\subset\R^d$, $d\in\{2,3\}$, there exist globally smooth divergence-free fields $w_1,w_2$ on $\R^d$, vanishing on $\R^d\setminus\Om$, with the following properties. Each field has a nonconstant smooth first integral $h_i$ with $h_i|_\Om\in H^1(\Om)$:
\begin{equation}\label{eq:first-integrals}
w_i\cdot\nabla h_i=0,\qquad h_i|_\Om\text{ is nonconstant},\qquad i=1,2.
\end{equation}
For every compact $\mathcal{K}\subset L^2(\Om)$, every $T>0$, and every $\eps>0$, there are piecewise-constant controls $u_1,u_2\geq0$ with finitely many intervals of constancy, satisfying $u_1u_2=0$ almost everywhere, such that
\begin{equation}\label{eq:main-mixing}
\sup_{f\in \mathcal{K}}\norm{\theta^u(T;f)-\bar f}_X<\eps.
\end{equation}
The fields depend only on the domain and fixed construction choices. The controls may depend on $\mathcal{K},T,\eps$, but not on the individual $f\in \mathcal{K}$.
\end{theorem}

Compactness throughout refers to the strong $L^2$ topology. The theorem gives one finite open-loop control for a whole compact family, including signed scalars and families with different spatial averages. It does not assert a uniform protocol for the entire $L^2$ unit ball or a fixed periodic mixer. Amplitudes are finite for each selected protocol, but no bound on amplitude, switching count, mixing rate, or control cost is asserted. The freedom to rescale amplitudes allows realization at any prescribed positive terminal time.

 Neither field alone can mix every scalar, since activation
of field $i$ leaves $h_i-\bar h_i$ unchanged and cannot mix that scalar. Switching exposes such surviving components to the other field.

The same design extends to transport preserving a prescribed positive measure. For density transport, the equilibrium is then the prescribed weight.

\begin{theorem}[Weighted mixing and density transport]\label{thm:weighted-main}
Let $\Om\subset\R^d$, $d\in\{2,3\}$, be a bounded, connected Lipschitz domain, and let $\rho\in W^{1,\infty}(\Om)$ satisfy $\rho\geq\rho_*>0$. Write
\[
M_{\rho}=\int_\Om\rho\dd,\qquad\Hrho=L^2(\Om,\rho\dd).
\]
There exist two fields $b_i\in W^{1,\infty}(\Om;\R^d)$ with globally Lipschitz zero extensions such that $\Div(\rho b_i)=0$, $\Div b_i\in L^\infty(\Om)$, and each has a nonconstant $H^1$ first integral. The fields depend only on $\Om,\rho$ and fixed construction choices. For constant $\rho$, they can be chosen as the globally smooth, boundary flat incompressible pair of Theorem~\ref{thm:main}, with nonconstant smooth first integrals.

For every compact $\mathcal{K}\subset\Hrho$, $T>0$, and $\eps>0$, one finite piecewise-constant control $u_1,u_2\geq0$, independent of the individual initial datum and with $u_1u_2=0$ almost everywhere, makes the solution of $\partial_t\theta+(u_1b_1+u_2b_2)\cdot\nabla \theta=0$ satisfy
\begin{equation}\label{eq:weighted-mixing}
\sup_{\theta_0\in \mathcal{K}}\left\|\theta^u(T;\theta_0)-\frac1{M_{\rho}}\int_\Om \theta_0\rho\dd\right\|_X<\eps.
\end{equation}
Consequently, for every compact $\mathcal{A}\subset L^2(\Om)$ whose elements have mass $M_{\rho}$, one such control makes the density solution of $\partial_tg+\Div((u_1b_1+u_2b_2)g)=0$ satisfy
\begin{equation}\label{eq:density-mixing}
\sup_{f\in \mathcal{A}}\norm{g^u(T;f)-\rho}_X<\eps.
\end{equation}
\end{theorem}

The weighted and ordinary $L^2$ norms are equivalent because the weight is bounded above and below. Appendix~\ref{app:weighted} proves the field construction and its transport consequences. The companion paper~\cite{HuFP} combines this theorem with diffusion and heat smoothing to steer the entire nonnegative $L^1$ mass class uniformly in $L^\infty$. That diffusive conclusion is a separate application.

\subsection{Contributions}
The main contributions of this work are a criterion that explains why switching
works and guides the selection of reference mixers, a construction
on general domains, and uniform control of compact scalar families.
\begin{enumerate}[label=\textup{(\roman*)}]

\item \emph{An invariant-projection criterion for switching design.}
We establish sufficient conditions for selecting reference velocity
fields whose finite switching achieves arbitrarily accurate mixing.
Assuming that each individual transport converges weakly in $L^2$
to its invariant projection, mixing compact families is equivalent
to the common invariant space consisting only of constants.
A uniform realization argument connects the classical alternating-projection theorem
to finite admissible switching protocols.

\item \emph{Two smooth fields on general domains.}
We construct two fixed, globally smooth incompressible fields
satisfying these conditions on every bounded, connected Lipschitz
domain in dimensions two and three. Both fields vanish to all
orders on the complement of the domain. 
The construction
covers nonconvex domains and domains with holes. We also construct pairs preserving prescribed positive weighted
measures. These fields need not be divergence-free.

\item \emph{Uniform control despite individual first integrals.}
The design permits individual first integrals. In fact,  each constructed
field admits infinitely many smooth first integrals. For every
prescribed strongly compact $L^2$ family and mixing tolerance,
one finite switching protocol controls the entire family, using
nonnegative amplitudes and activating one field at a time.
Two flows suffice and are minimal when every reference field
admits a nonconstant $L^2$ first integral. With unrestricted control
amplitudes, the protocol can be realized at any prescribed
positive terminal time.

\end{enumerate}
\subsection{Relation to prior work}

Constantin, Kiselev, Ryzhik, and Zlato\v{s}~\cite{CKRZ} study
enhancement of diffusion by steady incompressible advection.
They characterize relaxation enhancement by the absence of
nonconstant $H^1$ eigenfunctions of the transport generator.
Kiselev, Shterenberg, and Zlato\v{s}~\cite{KSZ} extend this
characterization to time-periodic flows, with the spectral condition
imposed on the one-period transport operator. They also construct
a smooth time-periodic incompressible flow on $\mathbb T^2$
that is Hamiltonian at every fixed time but is nevertheless
relaxation-enhancing. Their example demonstrates that time
dependence can overcome the first integral obstructions of
the frozen fields. In contrast, we establish a criterion that ensures mixing by
finite switching between fixed reference fields. The criterion
is expressed in terms of their individual invariant projections
and the intersection of their invariant spaces.  
The resulting conclusion concerns mixing by pure transport in
$(H^1)'$, uniformly over prescribed compact $L^2$ families of
initial scalars.
 Our companion paper~\cite{HuFP}
develops the additional diffusion and smoothing arguments needed
for uniform density steering in a strong norm.

Time-dependent stirring and switching between steady flows
are classical mechanisms for chaotic advection; see
Aref~\cite{Aref}. Several works construct explicit mixers
and establish quantitative mixing estimates.
Elgindi and Zlato\v{s}~\cite{EZ} construct time-periodic
universal mixers on cubes and tori in all dimensions,
using the folded Baker's map and its extensions, and obtain
exponential mixing for initial scalars with positive Sobolev
regularity. Elgindi, Liss, and Mattingly~\cite{ELM} prove
exponential mixing and optimal enhanced dissipation for
a time-periodic Lipschitz velocity field alternating between
two piecewise linear shears on $\mathbb T^2$.
Myers Hill, Sturman, and Wilson~\cite{MSW} establish
exponential decay of correlations for compositions of
orthogonal non-monotonic shears on $\mathbb T^2$ in suitable
parameter regions.
Our construction instead yields globally smooth pairs on every
bounded, connected Lipschitz domain in dimensions two
and three. In comparison with these quantitative results
for explicit mixers, we obtain qualitative mixing
controllability on general domains, without a rate estimate.
Recent work by Hu, Lai, and Wu~\cite{HLW} studies cellular flow
control on the square through a least-action formulation, using
the same trigonometric basis as the planar example in
Section~\ref{sec:examples}.

Approximate controllability of densities under restricted velocity parametrizations is also studied by Ruiz-Balet and Zuazua~\cite{RBZ} for neural transport equations. They construct controls within a neural-network ansatz and obtain $L^1$ approximate controllability between probability densities, together with quantitative bounds on the controls. In our incompressible setting, the velocity fields form a fixed
pair chosen once for the domain, and transport preserves the
distribution of scalar values. The objective is mixing toward
the spatial average in a weaker norm, uniformly over a prescribed
compact $L^2$ family. 
These are different controllability questions.

Action--angle coordinates and phase mixing for Hamiltonian flows
provide the analytic background for the individual projection
limits; see Bru\`e, Coti Zelati, and Marconi~\cite{BCM}.
Our convergence argument uses qualitative dephasing based on
almost-everywhere frequency variation. Related results connecting
mixing and enhanced dissipation appear in~\cite{FI,CDE}. 

Broader context includes mixing norms~\cite{MMP,Thiffeault,CZCIM}, stirring costs~\cite{Bressan,CDL,IKX,LTD}, self-similar and data-dependent mixers~\cite{ACM,YZ}, alternating periodic mixers~\cite{MSW,ELM,BCG}, and Lie-algebraic control~\cite{AS,AgrSach,Lobry}. Further studies incorporating controlled flow dynamics into transport and mixing processes can be found in~\cite{balogh2004optimal,eggl2022mixing,foures2014optimal,hu2018boundary,hu2020approximating,hu2023feedback,hu2018boundaryNS,hu2019approximating,koike2025relaxation,liu2008mixing}.

\subsection{Organization of the paper}

The rest of the work is organized as follows: Section~\ref{sec:mechanism} establishes the switching
criterion and its realization by finite transport segments.
Sections~\ref{sec:planar} and~\ref{sec:three} construct
the reference fields in dimensions two and three,
respectively, proving Theorem~\ref{thm:main}.
Section~\ref{sec:examples} presents explicit cellular pairs
on the square and cube.
Appendix~\ref{app:weighted} develops the weighted extension
and proves Theorem~\ref{thm:weighted-main}.
Appendix~\ref{app:cellular} provides the detailed cellular
verifications and further reference geometries.
\section{Invariant projections and finite switching protocols}\label{sec:mechanism}
For a globally Lipschitz field $V$, let $\Phi_V^t(x)$ denote the position at time $t$ of the particle starting at $x$:
\[
\frac{d}{dt}\Phi_V^t(x)=V(\Phi_V^t(x)),\qquad \Phi_V^0(x)=x.
\]
The superscript denotes elapsed time. Let $w_i$ be globally Lipschitz divergence-free fields on $\R^d$ whose flows $\Phi_i^t:=\Phi_{w_i}^t$ preserve $\Om$. The smooth constructions and explicit examples below satisfy these hypotheses. Set
\begin{equation}\label{eq:Xnorm}
X=(H^1(\Om))',\qquad
\norm{f}_X=\sup_{\norm{\varphi}_{H^1}\leq1}|\ip{f}{\varphi}|.
\end{equation}
Here the embedding  $L^2(\Om)\hookrightarrow X$ is compact. The geometric constructions, boundary flatness, and weak $L^2$ projection limits below require only a bounded open domain, with connectedness for the common-kernel conclusion. Lipschitz boundary regularity supplies the compact embedding used to obtain convergence in $X$.

A transported scalar keeps its value along particle paths. Its value at a current position is therefore the initial value at the backward-traced position. Define
\begin{equation}\label{eq:groups}
\begin{aligned}
S_i(s)f&=f\circ\Phi_i^{-s},\\
\mathcal{I}_i&=\{f\in L^2:S_i(s)f=f\text{ for all }s\in\R\},
\qquad P_i:L^2\longrightarrow \mathcal{I}_i.
\end{aligned}
\end{equation}
Here $P_i$ is the orthogonal projection and $S_i$ is unitary. The invariant space is the distributional kernel of $w_i\cdot\nabla$. Indeed, if $w_i\cdot\nabla \theta=0$, both the stationary function $\theta$ and $\theta\circ\Phi_i^{-t}$ solve the scalar transport equation with initial datum $\theta$. Uniqueness in $L^\infty_{\mathrm{loc}}(\R;L^2)$ identifies them. This follows from characteristic duality or transport uniqueness~\cite{DL}. Conversely, differentiating group invariance at zero against compactly supported smooth tests gives the distributional equation. The same argument applies to the weighted fields in Appendix~\ref{app:weighted}, since the weighted and ordinary $L^2$ norms are equivalent. For a field $b$ that is not divergence-free, we use the nonconservative distributional convention
\[
b\cdot\nabla \theta=\Div(b\theta)-(\Div b)\theta.
\]

In this work, we aim to construct two reference velocity
fields whose transport groups and invariant spaces satisfy
\begin{align}
S_i(s)f&\longrightarrow P_if\text{ in }X\quad(s\to+\infty),\quad f\in L^2(\Om),\tag{H1}\label{hyp:H1}\\
\mathcal{I}_1\cap \mathcal{I}_2&=\Span\{1\}.\tag{H2}\label{hyp:H2}
\end{align}
Condition~\eqref{hyp:H1} says that, as the activation duration
increases, each transport approaches its invariant projection
in the mixing norm. Condition~\eqref{hyp:H2} says that the
two invariant spaces intersect only in constants.
Hu, Lai, and Wu~\cite{HLW} established these conditions
and approximate mixing controllability by switching for
two-dimensional cellular flows on the square.

We first show that these conditions ensure mixing by finite
switching, and then construct fields satisfying them.
For the arguments below, we recall that on bounded subsets
of $L^2(\Omega)$, the compact embedding
$L^2(\Omega)\hookrightarrow X$ converts weak $L^2$
convergence into strong convergence in $X$.
Moreover, 
for each fixed finite $s$, volume preservation and the Sobolev chain rule give
\[
\norm{\varphi\circ\Phi_i^s}_{H^1}
\leq\max\{1,\operatorname{Lip}(\Phi_i^s)\}\norm{\varphi}_{H^1}.
\]
The duality identity $\ip{S_i(s)f}{\varphi}=\ip{f}{\varphi\circ\Phi_i^s}$ consequently extends $S_i(s)$ boundedly to $X$. These bounds need not be uniform in $s$.

Note that the groups are strongly continuous in $L^2$, which  follows first for smooth data from continuity of the flow and then for all data by density and unitarity. Their skew-adjoint generators are $-w_i\cdot\nabla$, with distributional domains $\{f\in L^2:w_i\cdot\nabla f\in L^2\}$. Indeed, differentiation against smooth tests gives one inclusion. For the converse, characteristic duality gives
\[
S_i(t)f-f=-\int_0^t S_i(s)(w_i\cdot\nabla f)\,ds
\quad\text{in }L^2,
\]
when the distributional derivative belongs to $L^2$. Strong continuity identifies the generator by division by $t$ and passage to zero. We use only positive transport times in the control construction.

\begin{remark}[Why the initial family is compact]\label{rem:compact}
Fix a nonzero mean-zero $\theta\in L^2(\Om)$ with $\norm{\theta}_2=1$. For every volume-preserving terminal transport $U$, the datum $f=U^{-1}\theta$ has unit norm and zero mean, but $\norm{Uf}_X=\norm{\theta}_X>0$. Thus no protocol can make the worst mixing error on the entire mean-zero $L^2$ unit ball arbitrarily small. For a prescribed compact family, the theorem instead selects one finite protocol for each terminal time and tolerance, independently of the individual datum in that family.
\end{remark}

\subsection{Uniform realization of projection products}
Alternating projections will remove the nonconstant components, but projections are not admissible controls. The next lemma replaces any finite projection product by actual transport segments, uniformly on a compact initial family;  see also \cite[Lemma\,7.4]{HLW}.
\begin{lemma}[Uniform realization of projection products]\label{lem:realization}
Let $\mathcal{K}\subset L^2(\Om)$ be compact, let $i_1,\ldots,i_m\in\{1,2\}$, and let $\zeta>0$. There exist finite positive times $s_1,\ldots,s_m$, common to all $\theta\in \mathcal{K}$, such that
\begin{equation}\label{eq:realization}
\sup_{\theta\in \mathcal{K}}\norm{S_{i_m}(s_m)\cdots S_{i_1}(s_1)\theta-P_{i_m}\cdots P_{i_1}\theta}_X<\zeta.
\end{equation}
\end{lemma}
\begin{proof}
Let $\iota:L^2(\Om)\to X$ be the continuous embedding. Unitarity of the transports and contractivity of the
orthogonal projections imply
\begin{equation}\label{eq:uniform-one}
\norm{S_i(s)-P_i}_{L^2\to X}\leq2\norm{\iota}\qquad(s\geq0).
\end{equation}
For compact $\mathcal{K}_{\rm aux}\subset L^2$ and $r>0$, choose a finite $L^2$ net $\{\theta_1,\ldots,\theta_N\}$ of radius $\delta<r/(4\norm{\iota})$. Hypothesis~\eqref{hyp:H1} supplies one threshold beyond which the error at all net points is smaller than $r/2$. For any $\theta\in \mathcal{K}_{\rm aux}$, choose $\theta_a$ within $\delta$. Then
\[
\norm{(S_i(s)-P_i)\theta}_X
\leq\norm{(S_i(s)-P_i)\theta_a}_X+2\norm{\iota}\norm{\theta-\theta_a}_2<r.
\]
Consequently
\begin{equation}\label{eq:uniform-compact}
\sup_{\theta\in \mathcal{K}_{\rm aux}}\norm{(S_i(s)-P_i)\theta}_X\longrightarrow0.
\end{equation}
Set $\mathsf{S}_j=S_{i_j}(s_j)$ and $\mathsf{P}_j=P_{i_j}$. The telescoping identity is
\begin{equation}\label{eq:telescoping}
\mathsf{S}_m\cdots \mathsf{S}_1-\mathsf{P}_m\cdots\mathsf{P}_1
=\sum_{j=1}^m \mathsf{S}_m\cdots \mathsf{S}_{j+1}(\mathsf{S}_j-\mathsf{P}_j)\mathsf{P}_{j-1}\cdots\mathsf{P}_1.
\end{equation}
Empty products are identities. Projections act on $L^2$ before the error is measured in $X$, and only transport operators act on that error afterward. No bounded extension of the projections to $X$ is needed.

Later transports can amplify an earlier approximation error in $X$. We therefore choose the times in reverse order, starting with $s_m$, so that this amplification is known when the earlier error tolerance is set. At step $j$, the later product $\mathsf{V}_j=\mathsf{S}_m\cdots \mathsf{S}_{j+1}$ is fixed and bounded on $X$. The set $\mathsf{P}_{j-1}\cdots\mathsf{P}_1\mathcal{K}$ is compact in $L^2$. By \eqref{eq:uniform-compact}, choose a positive finite $s_j$ with
\begin{equation}\label{eq:reverse-tolerance}
\sup_{\theta\in \mathcal{K}}\norm{(\mathsf{S}_j-\mathsf{P}_j)\mathsf{P}_{j-1}\cdots\mathsf{P}_1\theta}_X
<\frac{\zeta}{m\max\{1,\norm{\mathsf{V}_j}_{X\to X}\}}.
\end{equation}
Each summand in \eqref{eq:telescoping} is then uniformly smaller than $\zeta/m$ in $X$. Summing proves \eqref{eq:realization}.
\end{proof}

\begin{proposition}[Uniform transport mixing on compact sets]\label{prop:compact-mixing}
If $\mathcal{K}\subset L^2(\Om)$ is compact, then for every $\zeta>0$ there is a finite alternating product $S$ of positive-time transports such that
\begin{equation}\label{eq:compact-mixing}
\sup_{\theta\in \mathcal{K}}\norm{S\theta-P_0\theta}_X<\zeta,
\end{equation}
where $P_0\theta=|\Om|^{-1}\int_\Om \theta\dd$.
\end{proposition}
\begin{proof}
The von Neumann alternating-projection theorem~\cite{vonNeumann,Halperin} and \eqref{hyp:H2} give
\begin{equation}\label{eq:alternating}
(P_2P_1)^n\theta\longrightarrow P_0\theta\qquad\text{strongly in }L^2(\Om).
\end{equation}
The products and $P_0$ are contractions, so their difference has $L^2$ operator norm at most two. Given a finite $\delta$-net in $\mathcal{K}$, the error in $X$ is at most the maximum error at its net points plus $2\norm \iota\delta$. Choosing the net and then $n$ sufficiently large makes convergence uniform on $\mathcal{K}$. In particular choose $n$ so that
\[
\sup_{\theta\in \mathcal{K}}\norm{(P_2P_1)^n\theta-P_0\theta}_X<\zeta/2.
\]
Apply Lemma~\ref{lem:realization} to the alternating sequence of length $2n$, with tolerance $\zeta/2$. The triangle inequality proves \eqref{eq:compact-mixing}.
\end{proof}

\begin{corollary}[Arbitrary prescribed terminal time]\label{cor:time}
For a pair satisfying \eqref{hyp:H1}--\eqref{hyp:H2}, the conclusion of Proposition~\ref{prop:compact-mixing} can be implemented in every $T>0$.
\end{corollary}
\begin{proof}
Let $i_j\in\{1,2\}$ and $s_j>0$, $j=1,\ldots,m$, be the selected finite protocol. On $I_j=((j-1)T/m,jT/m)$ set $u_{i_j}=ms_j/T$ and $u_{3-i_j}=0$. Since the active spatial field is autonomous, its flow over $I_j$ depends only on the integrated amplitude,
\[
\int_{I_j}u_{i_j}(t)\,dt=s_j.
\]
The successive scalar transports are therefore $S_{i_1}(s_1),\ldots,S_{i_m}(s_m)$ in chronological order, yielding exactly the product selected in Proposition~\ref{prop:compact-mixing}. Values at switching instants are immaterial. All amplitudes are finite and nonnegative, and the two fields are never simultaneously active.
\end{proof}

\begin{samepage}
\begin{theorem}[Invariant-projection criterion for switching]\label{thm:criterion}
Let $w_1,w_2$ satisfy the Lipschitz, incompressibility, and domain-preservation hypotheses of this section, and suppose each individual transport has the projection limit \eqref{hyp:H1}. Then the following assertions are equivalent:
\begin{enumerate}[label=\textup{(\roman*)}]
\item $\mathcal{I}_1\cap \mathcal{I}_2=\Span\{1\}$.
\item For every compact $\mathcal{K}\subset L^2(\Om)$, every $T>0$, and every $\eps>0$, one finite piecewise-constant control $u_1,u_2\geq0$, with $u_1u_2=0$ almost everywhere, gives
\[
\sup_{f\in \mathcal{K}}\norm{\theta^u(T;f)-\bar f}_X<\eps.
\]
\end{enumerate}
\end{theorem}
\end{samepage}
\begin{proof}
Assume \textup{(i)} holds. Together with \eqref{hyp:H1},
this allows us to apply Proposition~\ref{prop:compact-mixing}
followed by Corollary~\ref{cor:time}, giving \textup{(ii)}.

Conversely, assume \textup{(ii)} holds. We show that
\textup{(i)} must hold, without using \eqref{hyp:H1}.
Suppose, for a contradiction, that there is a nonconstant common invariant $\theta\in L^2$. Replacing it by a nonconstant real or imaginary part if needed, put $f=\theta-\bar \theta\neq0$. Constants and $\theta$ are fixed by both groups, so $f$ is fixed by every finite switching product. The singleton $\mathcal{K}=\{f\}$ is compact, whereas every admissible switching protocol has
\[
\norm{\theta^u(T;f)-\bar f}_X=\norm f_X>0.
\]
Choosing $\eps=\norm f_X/2$ contradicts \textup{(ii)}. Thus every common invariant is constant.
\end{proof}

\begin{remark}[The role of the individual projection limit]\label{rem:criterion-scope}
Theorem~\ref{thm:criterion} characterizes mixing among pairs satisfying \eqref{hyp:H1}.
It does not assert that \eqref{hyp:H1} is necessary for every switching mixer. 
A constant common kernel alone is insufficient. For example, on $\mathbb T^2$, the constant fields $e_1,e_2$ have only constants as common invariants, but every switching product is a translation. Translation preserves each Fourier magnitude and the $(H^1)'$ norm, so it cannot mix a nonzero mean-zero scalar. The individual groups in this example fail \eqref{hyp:H1}.
\end{remark}

\section{Construction on planar domains}\label{sec:planar}
In the following discussion, we will focus on the constructions of flow fields satisfying conditions \eqref{hyp:H1}--\eqref{hyp:H2}. We choose two stream functions whose first-integral spaces intersect only in constants. 
We then adjust the speed along the orbits so that each transport converges weakly in \(L^2\) to its invariant projection.
We first record the elementary phase-mixing argument used throughout the constructions.

\begin{auxlemma}[Phase mixing with an almost-everywhere nonzero frequency derivative]\label{aux:phase}
Let $I\subset\R$ be an open interval and $\omega\in W^{1,\infty}_{\mathrm{loc}}(I)$ satisfy $\omega'(h)\neq0$ for almost every $h\in I$. For every $a_{\rm osc}\in L^1(I)$ and nonzero integer $\ell$,
\begin{equation}\label{eq:oscillatory}
\int_I a_{\rm osc}(h)e^{-2\pi i\ell t\omega(h)}\,dh\longrightarrow0
\qquad(t\to+\infty).
\end{equation}
\end{auxlemma}
\begin{proof}
We use the locally Lipschitz representative of $\omega$. First restrict to a compact interval $J\compactin I$, on which $\omega$ is Lipschitz. For a Borel set $E\subset\R$ of Lebesgue measure zero, the one-dimensional area formula~\cite[Proposition 4.3]{DeLellisGMT} gives
\[
\int_{J\cap\omega^{-1}(E)}|\omega'(h)|\,dh
=\int_E\#\{h\in J:\omega(h)=\xi\}\,d\xi=0.
\]
Since $|\omega'|>0$ almost everywhere, $J\cap\omega^{-1}(E)$ has measure zero. The finite complex measure
\[
\mathfrak m_J(E)=\int_{J\cap\omega^{-1}(E)}a_{\rm osc}(h)\,dh
\]
is therefore absolutely continuous with respect to Lebesgue measure. The Radon--Nikodym theorem supplies a density $\beta_J\in L^1(\R)$, with $\norm{\beta_J}_1\leq\int_J|a_{\rm osc}|$. By the defining identity for this pushforward measure,
\[
\int_J a_{\rm osc}(h)e^{-2\pi i\ell t\omega(h)}\,dh
=\int_\R \beta_J(\xi)e^{-2\pi i\ell t\xi}\,d\xi
\longrightarrow0
\]
by the Riemann--Lebesgue lemma. Finally choose $J\compactin I$ so that $\int_{I\setminus J}|a_{\rm osc}|$ is arbitrarily small. This bounds the omitted integral uniformly in time and proves~\eqref{eq:oscillatory}, including for unbounded $I$. No lower bound on $|\omega'|$ or continuous derivative is required.
\end{proof}

\paragraph{Frequency and period conditions.}
For a positive locally Lipschitz period $\mathcal{T}$, our normalized frequency is $\omega=1/\mathcal{T}$, so the almost-everywhere chain rule gives
\begin{equation}\label{eq:period-frequency-equivalence}
\omega'=-\frac{\mathcal{T}'}{\mathcal{T}^2},\qquad
\omega'\neq0\ \text{a.e.}\quad\Longleftrightarrow\quad \mathcal{T}'\neq0\ \text{a.e.}
\end{equation}
Thus the choice between period and frequency does not change the nondegeneracy condition for a fixed flow. The distinction from quantitative nonstationary-phase estimates is that the auxiliary lemma permits a null set of zero derivatives and requires only an $L^1$ correlation amplitude. Integration by parts, as used for quantitative estimates in~\cite[Appendix A]{BCM}, introduces factors $1/\omega'=-\mathcal{T}^2/\mathcal{T}'$ and derivatives of the amplitude and coefficients. Their control is not assumed here. The lemma proves convergence without a rate. In the construction below it is the period of the speed-modified field, rather than the original orbit period, whose derivative is nonzero almost everywhere.

\subsection{Positive stream functions with nondegenerate interior critical points}
Recall that a smooth function is Morse if its Hessian is invertible at every critical point. We first build a positive function flat on the complement, then use an exponential tilt to make both required stream functions Morse at once. Here and below, $E\compactin U$ means that $\overline E$ is compact and contained in the open set $U$.

Here and below, $E\Subset U$ means that $\overline E$
is compact and contained in the open set $U$.

\begin{lemma}[Simultaneous Morse stream functions]\label{lem:Morse}
Let $\Om\subset\R^2$ be bounded and open, and fix $\alpha\in\R\setminus\{0\}$. There is a function $\psi\in C^\infty(\R^2)$, positive on $\Om$ and zero on $\R^2\setminus\Om$, such that
\begin{equation}\label{eq:psi-pair}
\psi_1(x)=\psi(x),\qquad\psi_2(x)=e^{\alpha x_1}\psi(x)
\end{equation}
are both Morse functions in $\Om$. All their derivatives vanish on $\partial\Om$. Their positive superlevel sets are compactly contained in $\Om$, and their interior critical points are locally finite.
\end{lemma}
\begin{proof}
Choose countably many balls $B_j\compactin\Om$ covering $\Om$, and nonnegative $\chi_j\in C_c^\infty(\Om)$ positive on $B_j$. Choose $c_j>0$ so that
\begin{equation}\label{eq:bump-sum}
c_j\max_{|\mathbf m|\leq j}\norm{D^{\mathbf m}\chi_j}_\infty\leq2^{-j},\qquad
\psi_0=\sum_{j=1}^\infty c_j\chi_j.
\end{equation}
For any fixed derivative order $m$, the terms with $j\geq m$ have that derivative bounded by $2^{-j}$. Thus every derivative series converges uniformly after a finite initial portion, and termwise differentiation gives a globally smooth sum. Each summand and every derivative vanish on $\R^2\setminus\Om$, so the same is true of their sums, including on the boundary. Positivity follows because the balls cover $\Om$ and every coefficient is positive. Hence $\psi_0$ is positive precisely on $\Om$ and flat on its complement. Its support is contained in the compact set $\overline\Om$.

The map $\mathcal{L}=\nabla\log\psi_0:\Om\to\R^2$ is smooth. By Sard's theorem~\cite{Hirsch}, its critical values form a null set $E_{\rm crit}$. Choose $\mathbf a\in\R^2$ such that both $-\mathbf a$ and $-\mathbf a-\alpha e_1$ are regular values, and put $\psi=e^{\mathbf a\cdot x}\psi_0$. This is possible outside $(-E_{\rm crit})\cup(-E_{\rm crit}-\alpha e_1)$. An empty preimage is allowed for a regular value.

Set $\mathbf a_1=\mathbf a$, $\mathbf a_2=\mathbf a+\alpha e_1$, and $f_i(x)=\mathbf a_i\cdot x+\log\psi_0(x)$, so that $\psi_i=e^{f_i}$. Differentiating once and twice gives
\[
\begin{aligned}
\nabla\psi_i&=\psi_i(\mathbf a_i+\mathcal{L}),\\
D^2\psi_i&=\psi_i\left[D^2\log\psi_0
+(\mathbf a_i+\mathcal{L})\otimes(\mathbf a_i+\mathcal{L})\right].
\end{aligned}
\]
Here $v\otimes v=(v_jv_k)_{j,k}$ is the outer product, and the linear function $\mathbf a_i\cdot x$ has zero Hessian. At an interior critical point $x$ of $\psi_i$, the first identity and $\psi_i(x)>0$ imply $\mathbf a_i+\mathcal{L}(x)=0$. The outer-product term in the second identity therefore vanishes, yielding
\begin{equation}\label{eq:Morse-Hessian}
\mathcal{L}(x)=-\mathbf a_i,\qquad D^2\psi_i(x)=\psi_i(x)D^2\log\psi_0(x).
\end{equation}
The derivative of $\mathcal{L}$ is $D^2\log\psi_0$, which is invertible there by the regular-value choice. Since $\psi_i(x)>0$, \eqref{eq:Morse-Hessian} makes $D^2\psi_i(x)$ invertible as well. Multiplication by the exponential preserves smoothness and flatness. For $h>0$, the set $\{\psi_i\geq h\}$ is closed in a compact support and disjoint from the complement of $\Om$, hence compactly contained in $\Om$. Nondegenerate critical points are isolated. Their set is closed in $\Om$, so an infinite collection in any compact subset would have a critical accumulation point, contradicting isolation. Thus every compact subset of $\Om$ contains only finitely
many critical points.
\end{proof}

\subsection{Two incompressible fields with complementary invariants}
\begin{lemma}[The planar pair]\label{lem:planar-pair}
Suppose $\Om$ is also connected, and choose $\psi_1,\psi_2$ as in Lemma~\ref{lem:Morse}. There are $\lambda_1,\lambda_2>0$ such that
\begin{equation}\label{eq:planar-fields}
w_i=e^{\lambda_i\psi_i}\nabla^\perp\psi_i,\qquad
\nabla^\perp\psi=(-\partial_2\psi,\partial_1\psi),\qquad i=1,2,
\end{equation}
are globally smooth, divergence-free, and flat on the complement. Their transports converge weakly in $L^2$ to their invariant projections, and $\mathcal{I}_1\cap \mathcal{I}_2=\Span\{1\}$. If $\Om$ is Lipschitz, they satisfy \eqref{hyp:H1}--\eqref{hyp:H2}.
\end{lemma}
\begin{proof}
\emph{Regularity and invariant measure.}
The fields have bounded derivatives and vanish to every order on the complement of $\Om$. Their flows fix the complement and preserve $\Om$ by uniqueness. The identity $\Div(e^{\lambda_i\psi_i}\nabla^\perp\psi_i)=0$ gives volume preservation and unitarity.

\emph{Periodic annuli and the choice of speeds.}
First use $\wh w_i=\nabla^\perp\psi_i$. There are finitely many critical points in each compact positive superlevel set. Taking the union over levels $1/n$ proves countability. Their values can accumulate only at zero, since every positive superlevel set contains only finitely many of them. A nonempty regular positive level is a compact
one-dimensional manifold with finitely many connected
components, each diffeomorphic to a circle.

Here is the continuation giving the annular decomposition. On a level interval containing no critical values, the smooth field $V=\nabla\psi_i/|\nabla\psi_i|^2$ satisfies $V\cdot\nabla\psi_i=1$. Over each compact subinterval, the corresponding closed level band is compactly contained in $\Om$ and $|\nabla\psi_i|$ is bounded away from zero. The $V$ flow therefore continues every level circle through that subinterval without loss or branching. Exhaustion of the level interval gives a product of that interval with a circle for each component. The regular-value intervals are countable, and each has finitely many circle families. Each excluded critical level has zero area: its regular points admit local curve charts, of which a countable collection suffices, and its critical points are isolated. Thus the countably many regular annuli cover $\Om$ up to a null set.

On one annulus write $h=\psi_i$ and let $C_h$ be its orbit. The period for $\wh w_i$ is smooth and positive:
\begin{equation}\label{eq:planar-period}
\wh{\mathcal{T}}_i(h)=\int_{C_h}\frac1{|\nabla\psi_i(x)|}\,d\ell(x).
\end{equation}
The multiplier $e^{\lambda_i h}$ is constant along $C_h$: it changes the travel time but not the orbit. This separates the choice of orbit geometry from the frequency variation needed for phase mixing. For \eqref{eq:planar-fields}, the period and frequency satisfy
\begin{equation}\label{eq:speed-frequency}
\mathcal{T}_i(h)=e^{-\lambda_i h}\wh{\mathcal{T}}_i(h),\qquad
\omega_i(h)=\frac{e^{\lambda_i h}}{\wh{\mathcal{T}}_i(h)},\qquad
\omega_i'=\omega_i\left(\lambda_i-\frac{\wh{\mathcal{T}}_i'}{\wh{\mathcal{T}}_i}\right).
\end{equation}
For a measurable function on a finite-measure set, only countably many values can have positive-measure level sets: for each $n$, only finitely many disjoint level sets can have measure at least $1/n$, and taking the union over $n$ proves the assertion. This concerns the measure of level sets, not the number of values in the range. Apply this to $\wh{\mathcal{T}}_i'/\wh{\mathcal{T}}_i$ on each annulus, using a finite-measure exhaustion if needed. Since the annuli are countable, choose one $\lambda_i>0$ outside their countable union of exceptional values. Then
\begin{equation}\label{eq:ae-shear}
\omega_i'(h)\neq0\qquad\text{for almost every regular }h
\end{equation}
on every annulus.

\emph{Convergence to the invariant projection.}
On one annulus, choose a smooth reference point $x_{*,i}(h)$ on each orbit and parameterize it by normalized travel time:
\[
\Xi_i(h,\vartheta)=\Phi_{\wh w_i}^{\,\vartheta\wh{\mathcal{T}}_i(h)}(x_{*,i}(h)),
\qquad \vartheta\in\R/\Z.
\]
Thus increasing $\vartheta$ by one traverses a complete orbit. This is a travel-time phase, not necessarily the polar angle. We write $\theta(h,\vartheta)$ for $\theta(\Xi_i(h,\vartheta))$. Since $\partial_\vartheta \Xi_i=\wh{\mathcal{T}}_i\wh w_i(\Xi_i)$, the original field has phase velocity $1/\wh{\mathcal{T}}_i$ and the modified field has phase velocity $\omega_i=e^{\lambda_i h}/\wh{\mathcal{T}}_i$. Coarea and normalized travel time give
\[
dx=\frac{d\ell\,dh}{|\nabla\psi_i|},\qquad
d\ell=|\nabla\psi_i|\wh{\mathcal{T}}_i(h)\,d\vartheta.
\]
Geometrically, $dh/|\nabla\psi_i|$ is the infinitesimal normal width between neighboring levels. Cancelling the gradient factors, and tracing the particle backward to obtain the scalar value, yields
\begin{equation}\label{eq:planar-angle}
dx=\wh{\mathcal{T}}_i(h)\,dh\,d\vartheta,\qquad
S_i(t)\theta(h,\vartheta)=\theta(h,\vartheta-t\omega_i(h)).
\end{equation}
The minus sign comes from the inverse flow in \eqref{eq:groups}. The usual action--angle representation is also used in~\cite{BCM}.

To identify the invariant space, let
$\widehat{\theta}_\ell(h)=\int_0^1\theta(h,\vartheta)e^{-2\pi i\ell\vartheta}\,d\vartheta$.
If $\theta$ is invariant, taking Fourier coefficients in \eqref{eq:planar-angle} gives $\widehat{\theta}_\ell e^{-2\pi i\ell t\omega_i}=\widehat{\theta}_\ell$ almost everywhere for each fixed $t$. Multiplying by $\wh{\mathcal{T}}_i\overline{\widehat{\theta}_\ell}$ and integrating gives
\[
\int_I\wh{\mathcal{T}}_i|\widehat{\theta}_\ell|^2\,dh
=\int_I\wh{\mathcal{T}}_i|\widehat{\theta}_\ell|^2e^{-2\pi i\ell t\omega_i}\,dh.
\]
The amplitude is integrable by Cauchy--Schwarz in $\vartheta$. For $\ell\neq0$, the right side tends to zero by the auxiliary lemma and \eqref{eq:ae-shear}. Hence $\widehat{\theta}_\ell=0$ almost everywhere. Conversely, phase-independent functions are invariant. Their orthogonal projection is therefore the zero Fourier mode, namely the average on each orbit:
\[
(P_i\theta)(h,\vartheta)=\widehat{\theta}_0(h)=\int_0^1\theta(h,\vartheta')\,d\vartheta'.
\]
Indeed, this average belongs to $L^2$ by Cauchy--Schwarz, and $\theta-\widehat{\theta}_0$ has zero phase average. Since the density $\wh{\mathcal{T}}_i(h)$ is independent of phase, $\theta-\widehat{\theta}_0$ is orthogonal to every phase-independent function. The orbit average can depend on $h$. It is not the spatial mean over the domain.

To compute the correlation on one regular annulus $\mathcal{R}$, first take finite Fourier expansions
\[
\theta(h,\vartheta)=\sum_\ell \widehat{\theta}_\ell(h)e^{2\pi i\ell\vartheta},\qquad
\varphi(h,\vartheta)=\sum_m\widehat{\varphi}_m(h)e^{2\pi im\vartheta},
\]
with coefficients in $C_c^\infty(I)$. Subtracting $P_i\theta=\widehat{\theta}_0$ removes the zero mode:
\[
(S_i(t)-P_i)\theta
=\sum_{\ell\neq0}\widehat{\theta}_\ell(h)e^{-2\pi i\ell t\omega_i(h)}
e^{2\pi i\ell\vartheta}.
\]
Using $dx=\wh{\mathcal T}_i(h)\,dh\,d\vartheta$
from \eqref{eq:planar-angle}, we obtain
\begin{align}\label{eq:Fourier-correlation}
&\ip{(S_i(t)-P_i)\theta}{\varphi}_{L^2(\mathcal R)}
=\int_{\mathcal R}
((S_i(t)-P_i)\theta)(x)\,
\overline{\varphi(x)}\,dx \nonumber\\
&\quad=\int_I\int_0^1
((S_i(t)-P_i)\theta)(h,\vartheta)\,
\overline{\varphi(h,\vartheta)}
\,\wh{\mathcal T}_i(h)\,d\vartheta\,dh\nonumber\\
&\quad=
\sum_{\ell\neq0}\sum_m
\int_I
\wh{\mathcal T}_i
\widehat{\theta}_\ell
\overline{\widehat{\varphi}_m}
e^{-2\pi i\ell t\omega_i(h)}
\left(\int_0^1 e^{2\pi i(\ell-m)\vartheta}
\,d\vartheta\right)\,dh
\nonumber\\
&\quad=
\sum_{\ell\neq0}
\int_I a_\ell(h)e^{-2\pi i\ell t\omega_i(h)}\,dh,
\qquad a_\ell=\wh{\mathcal{T}}_i \widehat{\theta}_\ell\overline{\widehat{\varphi}_\ell},
\end{align}
where by angular orthogonality $\int_0^1 e^{2\pi i(\ell-m)\vartheta}\,d\vartheta$
equals $1$ when $\ell=m$ and $0$ otherwise.
The sum is finite. More generally, Cauchy--Schwarz gives
\[
\norm{a_\ell}_{L^1(I)}
\leq\norm{\widehat{\theta}_\ell}_{L^2(I,\wh{\mathcal{T}}_i\,dh)}
\norm{\widehat{\varphi}_\ell}_{L^2(I,\wh{\mathcal{T}}_i\,dh)}.
\]
The auxiliary phase-mixing lemma and \eqref{eq:ae-shear} imply decay of every nonzero mode.

Finite sums of such functions on finitely many annuli are dense in $L^2(\Om)$. To see this, first retain finitely many annuli, then restrict \(h\) to compact subintervals of their regular-level intervals. The omitted parts can be made arbitrarily small in \(L^2\). On each retained compact interval the period is smooth, positive, and bounded above and below. Fourier polynomials are dense in the angular variable, and the finitely many coefficients can be approximated by $C_c^\infty(I)$ functions in the weighted $L^2$ norm. These steps give the asserted density.

Unitarity and orthogonal contractivity yield $\norm{S_i(t)-P_i}_{2\to2}\leq2$. For approximations $\theta_n\to \theta$ and $\varphi_n\to\varphi$ from the dense class,
\[
\left|\ip{(S_i(t)-P_i)\theta}{\varphi}-\ip{(S_i(t)-P_i)\theta_n}{\varphi_n}\right|
\leq2\norm{\theta-\theta_n}_2\norm{\varphi}_2
+2\norm{\theta_n}_2\norm{\varphi-\varphi_n}_2.
\]
First let $t\to\infty$ and then $n\to\infty$. Hence
\begin{equation}\label{eq:planar-weak}
S_i(t)\theta\rightharpoonup P_i\theta\quad\text{in }L^2(\Om),\qquad t\to+\infty.
\end{equation}
On a Lipschitz domain the bounded family $S_i(t)\theta-P_i\theta$ therefore converges to zero in $X$ by compact embedding. This is convergence of the transported state itself, without time averaging.

\emph{Only constants are common invariants.}
Let $\theta\in \mathcal{I}_1\cap \mathcal{I}_2$. Multiplying the invariance equations by the locally positive smooth speed factors gives $Z_i\cdot\nabla \theta=0$, where $Z_i=\nabla^\perp\psi_i$. The exponential tilt in \eqref{eq:psi-pair} was chosen so that subtracting these two equations isolates a vertical derivative. In fact,
\begin{equation}\label{eq:Zrelation}
Z_2=e^{\alpha x_1}(Z_1+\alpha\psi e_2)
\end{equation}
and positivity of $\psi$ imply
\begin{equation}\label{eq:planar-invariance}
\partial_2\theta=0,\qquad (\partial_2\psi)\partial_1\theta=0
\qquad\text{in }\D'(\Om).
\end{equation}
These identities do not permit discarding the zero set of $\partial_2\psi$. The following argument also rules out jumps there.

Fix $(a,b)\in\Om$, and let $J_a$ be the component of $\{y:(a,y)\in\Om\}$ containing $b$. This is a bounded open interval with endpoints on $\partial\Om$. The function $\psi(a,\cdot)$ is positive in $J_a$ and zero at its endpoints, so $\partial_2\psi(a,b_*)\neq0$ at some $b_*\in J_a$. The segment from $b$ to $b_*$ is compactly contained in this vertical section. Choose intervals $I\ni a$ and $J\subset J_a$ containing that segment with $I\times J\compactin\Om$. Shrink $I$ so that $\partial_2\psi\neq0$ on $I\times J_*$ for a smaller interval $J_*\ni b_*$.

The first identity in \eqref{eq:planar-invariance} gives $\theta(x_1,x_2)=c(x_1)$ almost everywhere on $I\times J$. This follows by tensor-product tests and the one-dimensional fact that a distribution with zero derivative on an interval is constant. On $I\times J_*$, multiplication by the smooth reciprocal of the nonvanishing $\partial_2\psi$ in the second identity gives $\partial_1\theta=0$. For $\varphi\in C_c^\infty(I)$, choose $\chi\in C_c^\infty(J_*)$ with integral one. The product test removes the second variable:
\[
\begin{aligned}
\ip{c'}{\varphi}
&=-\int_Ic(x_1)\varphi'(x_1)\,dx_1\\
&=-\int_{I\times J_*}\theta(x)\varphi'(x_1)\chi(x_2)\,dx
=\ip{\partial_1\theta}{\varphi\chi}=0.
\end{aligned}
\]
Thus $c'=0$ in $\D'(I)$, so $c$ is constant on $I$, and $\theta$ is constant near the original point $(a,b)$. These neighborhoods cover $\Om$ and  local constants agree on overlaps. A finite chain of overlapping neighborhoods along any path in the connected open set $\Om$ makes the constant global.
\end{proof}

\begin{proof}[Proof of Theorem~\ref{thm:main} in dimension two]
Choose the fields of Lemma~\ref{lem:planar-pair} once for the given domain. They satisfy the hypotheses of Theorem~\ref{thm:criterion}, so each compact family, terminal time, and tolerance admit the required common nonnegative switching control. Each $\psi_i$ is a first integral because $w_i\cdot\nabla\psi_i=e^{\lambda_i\psi_i}\nabla^\perp\psi_i\cdot\nabla\psi_i=0$. It is smooth with bounded derivatives, hence belongs to $H^1(\Om)$, and is nonconstant since it is positive inside and zero on the boundary. Its range contains an interval. A polynomial vanishing on that interval is identically zero, so the powers of $\psi_i$ are linearly independent and give infinitely many smooth first integrals. All field choices precede the choice of initial family and control parameters.
\end{proof}

\begin{remark}[Geometry and qualitative convergence]\label{rem:geometry}
In proving convergence, we first approximate the initial scalar in $L^2$ by functions supported in finitely many regular annular regions, away from critical levels and the boundary. Unitarity controls the omitted part uniformly in time. This procedure gives neither a uniform shear bound nor a quantitative mixing rate.
\end{remark}

\section{Construction on three-dimensional domains}\label{sec:three}

The construction on three-dimensional domains has two tasks.
First, build a slice flow whose variation in orbit periods
gives the individual projection limit. Second, deform its
orbits by a volume-preserving change of coordinates so that
the original and deformed fields have only constant common
invariants. Conjugacy preserves the individual projection
limit while changing the geometry of the invariant spaces.

In three dimensions, two field values span at most a plane,
so the pointwise spanning argument used in two dimensions
is not sufficient. We use iterated Lie brackets to obtain
additional directions along which a common invariant must
also be constant. The main geometric difficulty is choosing
a deformation within this conjugacy class such that the two
fields and their iterated brackets span $\mathbb R^3$ on
a connected open set of full measure.

\subsection{A slice flow with a projection limit}
\begin{lemma}[A boundary flat slice flow]\label{lem:slice}
Let $\Om\subset\R^3$ be bounded and open. There are $\psi\in C^\infty(\R^3)$, positive precisely on $\Om$ and flat on its complement, and $\lambda>0$ such that
\begin{equation}\label{eq:slice-field}
w=e^{\lambda\psi}(-\partial_2\psi,\partial_1\psi,0)
\end{equation}
is divergence-free, vanishes on $\R^3\setminus\Om$, and has an interior zero set $\mathcal{Z}$ that is a closed embedded one-dimensional submanifold of $\Om$. Its transport converges weakly in $L^2$ to its invariant projection. On a bounded Lipschitz domain, it satisfies \eqref{hyp:H1}.
\end{lemma}
\begin{proof}
\emph{Regular circles on almost every slice.}
The bump sum \eqref{eq:bump-sum}, now in $\R^3$, gives a globally smooth $\psi_0$ positive precisely on $\Om$ and flat on its complement. Define
\[
\mathcal{L}=(\partial_1\log\psi_0,\partial_2\log\psi_0):\Om\longrightarrow\R^2.
\]
Choose $\mathbf a=(a_1,a_2)\in\R^2$ so that $-\mathbf a$ is a regular value, meaning that $D\mathcal{L}(x):\R^3\to\R^2$ is onto whenever $\mathcal{L}(x)=-\mathbf a$, and put $\psi=e^{a_1x_1+a_2x_2}\psi_0$. Sard's theorem permits this choice. Then
\begin{equation}\label{eq:zero-curve}
\mathcal{Z}=\{\partial_1\psi=\partial_2\psi=0\}=\mathcal{L}^{-1}(-\mathbf a)
\end{equation}
is a closed embedded curve in the interior and has three-dimensional measure zero.

Write $z=x_3$, $\Om_z=\{(x_1,x_2):(x_1,x_2,z)\in\Om\}$, and $\psi_z(x_1,x_2)=\psi(x_1,x_2,z)$. Consider the height map $\operatorname{ht}:\mathcal{Z}\to\R$, $\operatorname{ht}(x)=x_3$. For $x\in \mathcal{Z}$, the identities $\partial_i\psi=\psi(a_i+\mathcal{L}_i)$, $i=1,2$, give $\mathbf a+\mathcal{L}(x)=0$. Differentiating them therefore yields
\[
\mathsf{M}(x):=D(\partial_1\psi,\partial_2\psi)(x)=\psi(x)D\mathcal{L}(x),\qquad
\operatorname{rank}\mathsf{M}(x)=\operatorname{rank}D\mathcal{L}(x)=2,
\]
where the rank follows from $\psi(x)>0$ and the regular-value choice of $-\mathbf a$. Decompose this matrix into its horizontal block and vertical column:
\[
\mathsf{M}(x)=\begin{pmatrix}\mathsf{H}&\mathbf c_3\end{pmatrix},\qquad
\mathsf{H}=\begin{pmatrix}\psi_{11}&\psi_{12}\\\psi_{12}&\psi_{22}\end{pmatrix}(x)
=D^2\psi_z(x_1,x_2),\qquad
\mathbf c_3=\begin{pmatrix}\psi_{13}\\\psi_{23}\end{pmatrix}(x).
\]
For $x\in \mathcal{Z}$, let $T_x\mathcal{Z}$ denote the tangent line to $\mathcal{Z}$ at $x$: its vectors are the velocities of smooth curves in $\mathcal{Z}$ passing through $x$, namely
\[
T_x\mathcal{Z}:=\{\gamma'(0):\gamma:(-\delta,\delta)\to \mathcal{Z}\text{ smooth},\quad
\gamma(0)=x,\ \delta>0\}.
\]
The derivative $D\operatorname{ht}(x):T_x\mathcal{Z}\to\R$ measures the change of height along these curves. The regular-level-set theorem and the chain rule give
\[
T_x\mathcal{Z}=\ker \mathsf{M}(x),\qquad \dim T_x\mathcal{Z}=1,\qquad
D\operatorname{ht}(x)v=v_3\quad(v\in T_x\mathcal{Z}).
\]
Thus
\[
\begin{aligned}
\det \mathsf{H}=0
&\iff \exists\,u\in\R^2\setminus\{0\}:\quad
\mathsf{M}(x)\binom{u}{0}=\mathsf{H}u=0\\
&\iff T_x\mathcal{Z}\subset\R^2\times\{0\}\\
&\iff D\operatorname{ht}(x)=0.
\end{aligned}
\]
The middle equivalence uses the one-dimensionality of $T_x\mathcal{Z}$. Consequently, regularity of the height at $x$ gives
\[
D\operatorname{ht}(x)\neq0\quad\Longrightarrow\quad
\det D^2\psi_z(x_1,x_2)\neq0.
\]
By Sard's theorem, for almost every $z$ every point of $\mathcal{Z}$ at height $z$ is regular for $\operatorname{ht}$. Hence $\psi_z$ is Morse for almost every $z$, even when $\Om_z$ has several components. Moreover,
\[
\{\psi_z\geq h\}\compactin\Om_z\qquad(h>0).
\]

On each such slice, the critical points are locally finite, with finitely many above any fixed positive level. Their critical values are countable, and the corresponding level sets have planar measure zero, by local coordinates at regular points and isolation of critical points. Every remaining nonempty level component is a compact one-dimensional manifold, hence a circle. The exceptional slices have zero volume by Fubini.

\emph{Orbit coordinates and the choice of speed.}
Put $\wh w=(-\partial_2\psi,\partial_1\psi,0)$. Its trajectories follow the regular level circles at fixed height $z$, with period
\begin{equation}\label{eq:slice-period}
\mathcal{T}(h,z)=\oint_{\{\psi_z=h\}\,\mathrm{component}}
\frac{d\ell}{|\nabla_{x_1,x_2}\psi_z|}.
\end{equation}
Each compact regular circle extends to a smooth local family parameterized by $(h,z)$. We construct this family by moving a circle between nearby stream-function levels and heights. The parameter map $\Lambda(x)=(\psi(x),x_3)$ records these two labels and its derivative acts by $D\Lambda\,v=(\nabla\psi\cdot v,v_3)$. Near the circle define
\[
V_h=\frac{(\partial_1\psi,\partial_2\psi,0)}{|\nabla_{x_1,x_2}\psi|^2},\qquad
V_z=e_3-(\partial_3\psi)V_h.
\]
The denominator is positive near the regular circle, and direct dot products give
\[
D\Lambda\,V_h=(1,0),\qquad
D\Lambda\,V_z=(\partial_3\psi,1)-(\partial_3\psi)(1,0)=(0,1).
\]
Thus the $V_h$ flow changes $h$ at unit rate with $z$ fixed, while the $V_z$ flow changes $z$ at unit rate with $h$ fixed. Compactness of the circle gives a common neighborhood and uniform short existence times. Successively applying these flows transports the circle to nearby fibers of $\Lambda$. The field $\wh w$ is nonzero on each transported circle, so each is one periodic orbit. Smooth parameterization of the fibers makes $\mathcal{T}(h,z)$ smooth and positive.

Choose a smooth reference point $x_*(h,z)$ on each of these circles and set
\[
\Xi(h,z,\vartheta)
=\Phi_{\wh w}^{\,\vartheta \mathcal{T}(h,z)}(x_*(h,z)),
\qquad \vartheta\in\R/\Z.
\]
The flow notation means that the particle starts at $x_*(h,z)$ and travels for time $\vartheta \mathcal{T}(h,z)$. We call this periodic coordinate description a family chart: $(h,z)$ identifies an orbit in the local family and $\vartheta$ specifies the position along it. A countable collection of such charts suffices by second countability. Different circles with the same labels $(h,z)$ are treated in separate charts, with their own periods. Since $\partial_\vartheta \Xi=\mathcal{T}\wh w(\Xi)$, these coordinates satisfy
\begin{equation}\label{eq:slice-angle}
dx=\mathcal{T}(h,z)\,dh\,dz\,d\vartheta,\qquad
w\cdot\nabla=\omega(h,z)\partial_\vartheta,\qquad
\omega(h,z)=\frac{e^{\lambda h}}{\mathcal{T}(h,z)}.
\end{equation}
The operator identity means that, for a smooth scalar $f$,
$(w\cdot\nabla f)\circ \Xi=\omega\,\partial_\vartheta(f\circ \Xi)$ by the chain rule. Thus particles keep $h,z$ fixed and advance in phase at rate $\omega$. The period $\mathcal{T}$ belongs to $\wh w$ and the modified field $w$ has period $e^{-\lambda h}\mathcal{T}$.

For the volume identity, apply planar coarea at fixed $z$ and then use normalized travel time:
\[
dx_1dx_2=\frac{d\ell\,dh}{|\nabla_{x_1,x_2}\psi|},\qquad
d\ell=|\nabla_{x_1,x_2}\psi|\mathcal{T}(h,z)\,d\vartheta.
\]
The gradient factors cancel, and multiplying by $dz$ gives \eqref{eq:slice-angle}. This calculation uses only interior regular circles, with no slice-boundary coordinates.

Exhaust each chart's parameter domain by finite-measure sets. The values $c$ for which $\{\mathcal{T}_h/\mathcal{T}=c\}$ has positive two-dimensional measure on one such set are countable, by the level-set observation in Lemma~\ref{lem:planar-pair}. Choose $\lambda>0$ outside the countable union over all charts and exhaustion sets. Then
\begin{equation}\label{eq:slice-shear}
\partial_h\omega=\omega(\lambda-\mathcal{T}_h/\mathcal{T})\neq0
\quad\text{for almost every }(h,z).
\end{equation}

\emph{The projection limit.}
The family charts may overlap. To assign every orbit to just one chart, let $\mathcal{U}_j$ be the open image of the $j$th chart, saturated in the sense that it contains complete orbits, and set $\mathcal{E}_j=\mathcal{U}_j\setminus\bigcup_{k<j}\mathcal{U}_k$. The $\mathcal{E}_j$ are disjoint Borel sets, each a union of complete circles, and cover almost every point by the preceding slice argument. In chart $j$, the set $\mathcal{E}_j$ corresponds to a measurable subset $\mathcal{Q}_j$ of its parameter rectangle times $\R/\Z$: membership can be tested on the chart's continuous reference section. The characteristic functions of $\mathcal{E}_j$ commute with transport and circle averaging. Thus no orbit is counted twice, and cutoffs are taken on orbit parameters rather than on individual points of a circle.

On the retained part of chart $\Xi_j$, define the orbit average explicitly by
\[
(P\theta)(\Xi_j(h,z,\vartheta))
:=\int_0^1\theta(\Xi_j(h,z,\vartheta'))\,d\vartheta'
\quad\text{for almost every }(h,z)\in \mathcal{Q}_j.
\]
The result is independent of phase. Using  Cauchy--Schwarz gives $|\int_0^1\theta\,d\vartheta'|^2\leq\int_0^1|\theta|^2\,d\vartheta'$. Integration against $\mathcal{T}(h,z)\,dh\,dz$ and summation over the disjoint pieces show $\norm P_{2\to2}\leq1$. The invariant-space argument from the planar proof applies for almost every fixed $z$, by \eqref{eq:slice-shear} and Fubini, and identifies invariants with phase-independent functions. Since the density is independent of phase, $\theta-P\theta$ is orthogonal to those functions. Thus $P$ is the orthogonal invariant projection.

For finite phase Fourier sums on a retained chart, each nonzero-mode correlation has the form
\[
\int_{J}\int_I a_\ell(h,z)e^{-2\pi i\ell s\omega(h,z)}\,dh\,dz,
\qquad a_\ell\in L^1(I\times J),\quad\ell\neq0.
\]
Here the coefficient includes the period density and is extended by zero off $\mathcal{Q}_j$. Cauchy--Schwarz gives its $L^1$ integrability. By \eqref{eq:slice-shear} and Fubini, $\partial_h\omega(\cdot,z)\neq0$ almost everywhere on $I$ for almost every $z\in J$. The auxiliary phase-mixing lemma gives decay of the inner integral for those $z$. Its absolute value is bounded by $\int_I|a_\ell(h,z)|\,dh$, which is integrable in $z$, so dominated convergence proves decay of the full correlation.

The density argument can be performed entirely on invariant
sets. Since the $\mathcal E_j$ are disjoint,
\[
\sum_j \norm{1_{\mathcal E_j}f}_2^2=\norm f_2^2.
\]
Retaining finitely many of these sets leaves an arbitrarily
small $L^2$ remainder for both the scalar and the test function.
Within each retained chart, restrict $(h,z)$ to a compact
subset of the parameter domain, chosen so that the discarded
portions of both functions have arbitrarily small $L^2$ norms.

The positive smooth period density is bounded above and below on a retained compact set. Parseval's identity then gives approximation by finite angular Fourier sums whose coefficients are weighted $L^2$ functions on $\mathcal{Q}_j$. No smoothness of the measurable set $\mathcal{Q}_j$ is required. This proves density of the class used above. Unitarity and $\norm P\leq1$ extend the correlation limit to arbitrary data and tests.  Using the same two-error estimate as in Lemma~\ref{lem:planar-pair} yields
\[
S(s)\theta\rightharpoonup P\theta\quad\text{in }L^2(\Om),\qquad s\to+\infty.
\]
Compact embedding gives \eqref{hyp:H1} on Lipschitz domains and direct differentiation of \eqref{eq:slice-field} proves incompressibility. Finally, global smoothness, compact support, and flatness give bounded derivatives and a globally Lipschitz flow fixing the complement and preserving $\Om$.
\end{proof}

\subsection{Removing common invariants within the conjugacy class}\label{sec:conjugate}
A smooth diffeomorphism $\Psi$ deforms a vector field $V$ by its pushforward:
\[
(\Psi_*V)(x)=D\Psi(y)V(y),\qquad y=\Psi^{-1}(x).
\]
This is the velocity of the deformed trajectory $\Psi(\Phi_V^t(y))$. Differentiating that trajectory gives the flow identity
\[
\Phi_{\Psi_*V}^t=\Psi\circ\Phi_V^t\circ\Psi^{-1}.
\]
Thus conjugacy preserves the period of each orbit. When $\Psi$ preserves volume, composition with $\Psi^{-1}$ is unitary on $L^2$ and transfers the individual projection limit. We seek such a deformation for which the original and deformed fields have no nonconstant common invariant.

We use the bracket convention
\[
[V,W]=(V\cdot\nabla)W-(W\cdot\nabla)V,\qquad
[V\cdot\nabla,W\cdot\nabla]=[V,W]\cdot\nabla.
\]
The first bracket is a vector field and the second is the commutator of the associated differential operators. Write $\ad_V^0W=W$ and $\ad_V^{k+1}W=[V,\ad_V^kW]$. An $r$-jet at a point means the values of all component derivatives through order $r$ there. It is compatible with divergence zero when these derivatives satisfy the corresponding differentiated divergence identities.

Lobry's genericity theorem~\cite{Lobry} treats unrestricted pairs. Here one field is fixed and the other is restricted to its volume-preserving conjugacy class. The next lemma supplies the local jet variations available within this class, which we will use in finite-dimensional parametric transversality~\cite{Hirsch}.

\begin{samepage}
\begin{lemma}[Local divergence-free jet freedom]\label{lem:local-jet}
Let $Y$ be a smooth divergence-free field on an open subset of $\R^3$, with $Y(p)\neq0$. For every nonnegative integer $r$, infinitesimal pushforward variations of $Y$ by flows of smooth divergence-free fields compactly supported near $p$ realize every compatible divergence-free $r$-jet at $p$.
\end{lemma}
\end{samepage}
\begin{proof}
We first choose coordinates in which motion along $Y$ is translation in the first coordinate and the volume element remains Euclidean. An ordinary flow box is obtained by flowing a small transverse surface:
\[
\mathcal{H}(s,v_2,v_3)=\Phi_Y^s(\gamma_\perp(v_2,v_3)),\qquad
\partial_s\mathcal{H}=Y(\mathcal{H}).
\]
Here $\gamma_\perp$ parameterizes a surface through $p$ whose tangent plane does not contain $Y(p)$. The columns of $D\mathcal{H}$ at the base point are therefore independent, so $\mathcal{H}$ is locally invertible. In these coordinates $Y=\partial_s$, meaning $(Y\cdot\nabla_x f)\circ \mathcal{H}=\partial_s(f\circ \mathcal{H})$. Let $j_{\rm box}=|\det D\mathcal{H}|>0$. Differentiating $\partial_s\mathcal{H}=Y(\mathcal{H})$ and using the determinant derivative gives
\[
\partial_s(D\mathcal{H})=DY(\mathcal{H})D\mathcal{H},\qquad
\partial_sj_{\rm box}=(\Div Y)(\mathcal{H})j_{\rm box}=0.
\]
Thus $dx=j_{\rm box}(v_2,v_3)\,ds\,dv_2\,dv_3$. Set
\[
\xi_1=s,\qquad \xi_2=v_2,\qquad
\xi_3=\int_0^{v_3}j_{\rm box}(v_2,\tau)\,d\tau.
\]
This change has determinant $j_{\rm box}$ and leaves $s$ unchanged. Hence $d\xi_1d\xi_2d\xi_3=dx$ and $Y=\partial_{\xi_1}$, the constant coordinate field $(1,0,0)$. Center these volume coordinates at $p$. The smooth statement is sufficient  here. A Lipschitz extension is treated by Bessa  \cite{Bessa}.

Represent the desired divergence-free $r$-jet by its degree-$r$ Taylor polynomial $Z_{\rm jet}$, which satisfies $\Div Z_{\rm jet}=0$ because the jet is compatible. We need a divergence-free primitive with $\partial_{\xi_1}\eta=Z_{\rm jet}$. Integration in $\xi_1$ gives the primitive. Moreover,  a correction independent of $\xi_1$ cancels its divergence without changing that derivative. Define
\begin{equation}\label{eq:jet-primitive}
\eta(\xi)=\int_0^{\xi_1}Z_{\rm jet}(\tau,\xi_2,\xi_3)\,d\tau
-\left(0,\int_0^{\xi_2}Z_{\rm jet}^1(0,\tau,\xi_3)\,d\tau,0\right).
\end{equation}
Then $\partial_{\xi_1}\eta=Z_{\rm jet}$ and $\Div\eta=0$. Indeed, integration of $\Div Z_{\rm jet}=0$ shows that the divergence of the first term is $Z_{\rm jet}^1(0,\xi_2,\xi_3)$, which the second term cancels. On a smaller ball centered at zero a vector potential is supplied, for example, by
\[
\mathcal{V}(\xi)=-\int_0^1t\,\xi\times\eta(t\xi)\,dt.
\]
The identity $\Div\eta=0$ gives $\nabla_\xi\times \mathcal{V}=\eta$, by integrating the derivative of $t^2\eta(t\xi)$. Multiplying $\eta$ directly by a cutoff would introduce the divergence $\nabla\chi\cdot\eta$. Instead, choose $\chi$ supported in this ball and equal to one near zero, and cut off the potential:
\[
\eta_c=\nabla_\xi\times(\chi \mathcal{V}),\qquad
\Div\eta_c=0,\qquad \eta_c=\eta\text{ near }0.
\]
Thus compact support is obtained without changing the desired jet. If $\kappa$ is the volume chart from physical coordinates to $\xi$ coordinates, the field $(\kappa^{-1})_*\eta_c$, extended by zero, is an admissible smooth perturbation supported in the prescribed physical neighborhood.

Let $\Theta_t$ be the flow of this physical perturbation. Here $t$ is deformation time, independent of travel along $Y$. In the $\xi$ coordinates, its first-order expansions are $\Theta_t(\xi)=\xi+t\eta_c(\xi)+O(t^2)$ and $\Theta_t^{-1}(\xi)=\xi-t\eta_c(\xi)+O(t^2)$. Substitution into the pushforward formula, at a fixed spatial point, gives
\[
(\Theta_t)_*Y=Y+t(D\eta_c\,Y-DY\,\eta_c)+O(t^2).
\]
Consequently, near zero,
\begin{equation}\label{eq:pushforward-variation}
\left.\frac{d}{dt}(\Theta_t)_*Y\right|_{t=0}
=-[\eta_c,Y]=\partial_{\xi_1}\eta_c=Z_{\rm jet}.
\end{equation}
Here $Y=\partial_{\xi_1}$ and $\eta_c=\eta$ near zero, so the sign agrees with the bracket convention above. The primitive supplies the required derivatives of order $r+1$ of the perturbing field, so that its infinitesimal pushforward has the prescribed derivatives through order $r$. A volume-preserving coordinate change acts linearly and invertibly on vector-field $r$-jets and preserves the differentiated divergence constraints. Thus the assertion holds in any volume coordinates, not only the coordinates flattening $Y$.
\end{proof}

\begin{lemma}[A conjugate with no nonconstant common invariant]\label{lem:conjugate}
Let $\Om\subset\R^3$ be bounded, connected, and open. Suppose $w\in C^\infty(\R^3;\R^3)$ is divergence-free, vanishes outside $\Om$, and its interior zero set $\mathcal{Z}$ is a closed embedded one-dimensional submanifold. There is a smooth volume-preserving diffeomorphism $\Psi$ of $\R^3$, equal to the identity outside $\Om$, for which $w$ and $\wt w=\Psi_*w$ have only constant common $L^2(\Om)$ invariants. More precisely, on
\begin{equation}\label{eq:N}
\mathcal{N}=\Om\setminus(\mathcal{Z}\cup\Psi(\mathcal{Z})),
\end{equation}
the fields $w,\wt w,[w,\wt w],\ldots,\ad_w^4\wt w$ span $\R^3$ at every point.
\end{lemma}
\begin{proof}
\emph{The rank condition and its local freedom.}
Fix a volume flow box $y$ for $w$, so $w=\partial_{y_1}=(1,0,0)$. Its coefficients are constant, hence $[w,Y]=\partial_{y_1}Y$ and $\ad_w^kY=\partial_{y_1}^kY$. The field $w$ already provides the first coordinate direction. The remaining two directions are recorded by the transverse components of these brackets. For $Y=\Psi_*w$, form
\begin{equation}\label{eq:BY}
\mathsf{B}_Y(y)=
\begin{pmatrix}
Y^2&\partial_1Y^2&\partial_1^2Y^2&\partial_1^3Y^2&\partial_1^4Y^2\\
Y^3&\partial_1Y^3&\partial_1^2Y^3&\partial_1^3Y^3&\partial_1^4Y^3
\end{pmatrix}(y)\in\R^{2\times5}.
\end{equation}
Rank two means that $w,Y,\ad_wY,\ldots,\ad_w^4Y$ span the tangent space. 
The ten entries can be varied independently while preserving the divergence-free constraints on derivatives through order four.
At a point placed at the origin, take
\[
Z_{\rm jet}(y)=\left(0,\sum_{k=0}^4a_k\frac{y_1^k}{k!},
\sum_{k=0}^4b_k\frac{y_1^k}{k!}\right).
\]
This polynomial is divergence-free and prescribes the ten entries. Wherever $Y\neq0$, Lemma~\ref{lem:local-jet}, applied in volume coordinates $\xi$ flattening $Y$, realizes every compatible divergence-free four-jet variation. Transfer between those $\xi$ coordinates and the fixed $y$ coordinates preserves this surjectivity. Hence the derivatives of the ten entries of $\mathsf{B}_Y$ along compactly supported volume-preserving postcompositions of $\Psi$ span $\R^{10}$.

The obstruction is the set of matrices of rank at most one. Its rank-one stratum has dimension $2+5-1=6$: writing a nonzero rank-one matrix as a column times a row introduces one redundant scaling. Thus
\[
\operatorname{codim}\{\operatorname{rank}=1\}=10-6=4,\qquad
\operatorname{codim}\{\operatorname{rank}=0\}=10.
\]
Both codimensions exceed the spatial dimension three. A transverse map from a three-dimensional region must therefore miss both strata. This explains the use of derivatives through order four: the resulting five columns make rank failure have codimension strictly larger than three. The local jet freedom supplies the perturbations needed to obtain this transversality within the conjugacy class.

\emph{The conjugacy space.}
A local perturbation must ultimately give one deformation valid throughout the domain. We impose rank conditions on a countable compact cover and show that each condition is open and dense. A complete space of admissible deformations then allows the Baire theorem to enforce all of them simultaneously.

Let $\mathcal{F}$ be the closed Fr\'echet space of smooth maps $\mathbf f:\R^3\to\R^3$ vanishing on $\R^3\setminus\Om$, with the $C^\infty$ seminorms on compact sets, and set
\[
\mathcal G=\{\Psi=\mathrm{Id}+\mathbf f:\mathbf f\in \mathcal{F},\ \det D\Psi=1\}.
\]
The determinant condition is closed in $\mathcal{F}$. Thus $\mathcal G$ is completely metrizable and nonempty, since it contains $\mathrm{Id}$, and the Baire theorem applies. Support is allowed to meet $\partial\Om$ and no inductive-limit topology is used.

Each such map is a local diffeomorphism by its determinant condition and is proper because it equals the identity off the fixed compact set $\overline\Om$. Its image is open by local invertibility and closed by properness, hence is all of $\R^3$. A proper local diffeomorphism is a covering. For a point outside both $\overline\Om$ and the compact image $\Psi(\overline\Om)$, the unique preimage is that same point. The covering therefore has one sheet and $\Psi$ is a global diffeomorphism. If an interior point mapped outside $\Om$, it would share its image with that fixed exterior point, contradicting injectivity. Surjectivity gives the reverse inclusion, so $\Psi(\Om)=\Om$. Postcomposition by the compactly supported volume-preserving flows above remains in $\mathcal G$.

Inversion is continuous in this smooth topology. All maps are the identity off a fixed compact set. Since $\det D\Psi_j=1$, the adjugate formula for matrix inverses turns uniform $C^1$ bounds into uniform bounds on $D\Psi_j^{-1}$. If $\Psi_j\to\Psi$, then
\[
\norm{\Psi_j^{-1}-\Psi^{-1}}_\infty
\leq\norm{D\Psi_j^{-1}}_\infty\norm{\Psi_j-\Psi}_\infty.
\]
Differentiating $\Psi_j\circ\Psi_j^{-1}=\mathrm{Id}$ successively gives convergence of all derivatives. In particular, $C^5$ convergence controls the four-jets of pushed-forward fields; see also~\cite[Chapter 2]{Hirsch}.

\emph{Open dense requirements.}
Cover $\Om\setminus \mathcal{Z}$ by countably many flow boxes for $w$, and exhaust each box by compact sets $K_{\rm sp}$. The zero set of the second field moves with $\Psi$, so we use positive thresholds to work on compact regions where it is nonzero. For each $K_{\rm sp}$ and positive integer $n$, require rank two on
\begin{equation}\label{eq:rank-threshold}
\{y\in K_{\rm sp}:|\Psi_*w(y)|\geq1/n\}.
\end{equation}
This requirement is open. Otherwise a convergent sequence $\Psi_j\to\Psi$ failing it would supply points $y_j\in K_{\rm sp}$ with a convergent subsequence to $y_*$. Continuity of the pushed-forward four-jet would give $|\Psi_*w(y_*)|\geq1/n$ and rank at most one at $y_*$, contradicting the requirement for $\Psi$.

It is also dense. Start with $\Psi_0$ and let $K_{\rm act}=\{y\in K_{\rm sp}:|\Psi_{0*}w(y)|\geq1/(2n)\}$. This set is compact and lies where that field is nonzero. At each of its points choose ten perturbation directions whose derivatives give an invertible ten-by-ten minor in the matrix-entry variation. Nonvanishing of that minor persists on a neighborhood of the point. A finite subcover of $K_{\rm act}$ gives finitely many smooth compactly supported divergence-free fields $\eta_1,\ldots,\eta_{N_{\rm par}}$. If $\Theta^a_t$ is the flow of $\eta_a$, use the parameter family
\[
\Psi_{\tau}=\Theta^{N_{\rm par}}_{\tau_{N_{\rm par}}}\circ\cdots\circ \Theta^1_{\tau_1}\circ\Psi_0,
\qquad\tau\in \mathcal{P}\subset\R^{N_{\rm par}}.
\]
At $\tau=0$, the parameter derivatives of
$\mathcal{B}(\tau,y)=\mathsf{B}_{(\Psi_\tau)_*w}(y)$ span all matrix entries on a neighborhood of $K_{\rm act}$. Choose a smaller neighborhood $O$ with compact closure in that neighborhood. A finite collection of the nonzero minors and continuity ensure that $\mathcal{B}$ is a submersion on $\mathcal{P}\times O$ after shrinking the parameter ball $\mathcal{P}$: its derivative is onto the ten-dimensional matrix space. The family tends to $\Psi_0$ in every smooth seminorm as $\tau\to0$, so it can be kept in any prescribed neighborhood of $\Psi_0$ in $\mathcal G$.

Only finite-dimensional parametric transversality is needed~\cite[Chapter 3]{Hirsch}. If $\mathcal{B}:\mathcal{P}\times O\to\R^{10}$ is a smooth submersion and $\Sigma$ is one of the deficient-rank strata, then $\mathcal{B}^{-1}(\Sigma)$ is a submanifold of dimension
\[
\dim \mathcal{P}+3-\operatorname{codim}\Sigma<\dim \mathcal{P}.
\]
Sard's theorem for its projection into $\mathcal{P}$, on countably many charts, shows that the parameters whose sections meet $\Sigma$ have measure zero. Apply this to both strata. Parameters arbitrarily close to zero therefore yield rank two on $O$. Keep the uniform field perturbation smaller than $1/(2n)$.
At any point of the compact set where the perturbed field has
magnitude at least $1/n$, the original field therefore has
magnitude greater than $1/(2n)$. Such points lie in the
neighborhood where the perturbation ensures rank two.
If the initial active set is empty, the original field has
magnitude less than $1/(2n)$ throughout the compact set.
A perturbation smaller than $1/(2n)$ then leaves the perturbed
field below the threshold $1/n$, so the requirement is vacuous.
This proves density.

The Baire theorem supplies a single $\Psi$ satisfying all requirements. The bracket span is full wherever both $w$ and $\Psi_*w$ are nonzero, namely on $\mathcal{N}$.

\emph{Distributional invariants.}
For a common invariant $\theta\in L^2(\Om)$, the equations $w\cdot\nabla \theta=\wt w\cdot\nabla \theta=0$ hold in distributions. The identity
\[
[V\cdot\nabla,W\cdot\nabla]\theta=[V,W]\cdot\nabla \theta
\]
holds for smooth coefficients and arbitrary distributions, by the product rule and cancellation of second derivatives. Induction shows that every iterated bracket used above annihilates $\theta$. Near any point of $\mathcal{N}$, choose a spanning triple $V_1,V_2,V_3$. Smooth inversion gives coefficients $a_{jk}$ with $e_j=\sum_ka_{jk}V_k$, hence $\partial_j\theta=\sum_ka_{jk}(V_k\cdot\nabla \theta)=0$. These are products of smooth functions with distributions and introduce no unaccounted derivative of a coefficient.

Note that the open set $\mathcal{N}$ is connected. Join any two points by a path in $\Om$, then perturb the interior of the path, keeping endpoints fixed, to be transverse to both closed embedded curves $\mathcal{Z}$ and $\Psi(\mathcal{Z})$. Since $1+1<3$, the perturbed path meets neither. This argument takes place on a compact subset of $\Om$ and also applies when infinitely many curve components approach the boundary. Thus $\theta$ is a single constant on $\mathcal{N}$. The removed curves have volume zero, so $\theta$ equals that constant almost everywhere on $\Om$.
\end{proof}

\begin{theorem}[The incompressible three-dimensional pair]\label{thm:three-pair}
On every bounded, connected Lipschitz domain in $\R^3$, there are two globally smooth divergence-free fields, flat on the complement, satisfying \eqref{hyp:H1}--\eqref{hyp:H2}. Each has a nonconstant smooth first integral.
\end{theorem}
\begin{proof}
Choose $w_1=w$ and $\psi$ from Lemma~\ref{lem:slice}. Lemma~\ref{lem:conjugate} supplies a volume-preserving $\Psi$ for which $w_2=\Psi_*w_1$ has only constants as common invariants with $w_1$. Explicitly,
\[
w_2(x)=D\Psi(\Psi^{-1}x)w_1(\Psi^{-1}x).
\]
This is globally smooth. Since $\Psi^{-1}$ preserves the complement and all derivatives of $w_1$ vanish there, the chain and product rules show that all derivatives of $w_2$ vanish there as well. For $\varphi\in C_c^\infty(\Om)$, change of variables and the chain rule give
\[
\int_\Om w_2\cdot\nabla\varphi\,dx
=\int_\Om w_1\cdot\nabla(\varphi\circ\Psi)\,dy=0,
\]
so $w_2$ is divergence-free.

The flow identity is $\Phi_2^t=\Psi\circ\Phi_1^t\circ\Psi^{-1}$. The map $Uf=f\circ\Psi^{-1}$ is unitary on $L^2$ by change of variables, and $S_2(t)=US_1(t)U^{-1}$. Its invariant space is $U\mathcal{I}_1$, so orthogonality gives $P_2=UP_1U^{-1}$. For arbitrary $f,\varphi\in L^2$,
\[
\ip{(S_2(t)-P_2)f}{\varphi}
=\ip{(S_1(t)-P_1)U^{-1}f}{U^{-1}\varphi}\longrightarrow0.
\]
Compact embedding proves \eqref{hyp:H1} for $w_2$ and Lemma~\ref{lem:conjugate} gives \eqref{hyp:H2}. The first integrals are $\psi$ and $\psi\circ\Psi^{-1}$, because the chain rule transfers $w_1\cdot\nabla\psi=0$ to the pushed-forward equation. Both are smooth, positive inside and zero on the boundary, hence nonconstant and in $H^1(\Om)$.
\end{proof}

\begin{remark}[Lie algebra rank condition and particle controllability]
On the connected open set $\mathcal{N}$, Lemma~\ref{lem:conjugate} gives the Lie algebra rank condition. The Chow--Rashevskii theorem~\cite[Chapter 5]{AgrSach} implies that the particle system $\dot x=u_1w(x)+u_2\wt w(x)$, restricted to $\mathcal{N}$ and with signed scalar controls, has a single orbit: any two points of $\mathcal{N}$ can be joined by a finite concatenation of signed flow segments contained in $\mathcal{N}$. Here the rank condition establishes the constant common $L^2$ kernel. Alternating invariant projections then supply a common scalar-mixing protocol for an entire compact family. Particle controllability alone does not give that uniform scalar conclusion.
\end{remark}

\begin{proof}[Proof of Theorem~\ref{thm:main} in dimension three]
Fix the pair of Theorem~\ref{thm:three-pair}. Theorem~\ref{thm:criterion} gives one admissible control for every compact initial family, terminal time, and tolerance. The field construction uses only the domain and fixed choices. Its two smooth first integrals and all their powers remain first integrals, with linear independence justified as in the planar case. This proves all assertions of Theorem~\ref{thm:main}.
\end{proof}

\section{Explicit cellular pairs on the square and cube}\label{sec:examples}
The general domain construction is qualitative. The following trigonometric fields give computable alternatives on the square and cube. They are tangent to the boundary and satisfy the same projection and common-kernel conditions, although their tangential boundary traces need not vanish.

\subsection{A planar cellular pair on the unit square}
On $(0,1)^2$, define the first two fields of the cellular basis used in~\cite{HLW}:
\begin{equation}\label{eq:square-fields}
w_k(y)=\begin{pmatrix}
-\sin(k\pi y_1)\cos(k\pi y_2)\\
\cos(k\pi y_1)\sin(k\pi y_2)
\end{pmatrix},\qquad k=1,2.
\end{equation}
They are Hamiltonian fields $w_k=\nabla^\perp \psi_k^{\rm cell}$ with $\psi_k^{\rm cell}=(k\pi)^{-1}\sin(k\pi y_1)\sin(k\pi y_2)$, so they are smooth and divergence-free and $\psi_k^{\rm cell}$ is a nonconstant smooth first integral. Their normal components vanish on every boundary edge because of the sine factor in the corresponding component. On each regular cell the streamline label $h=|\sin(k\pi y_1)\sin(k\pi y_2)|$ has period
\begin{equation}\label{eq:square-period}
\mathcal{T}_k(h)=\frac4{k\pi}\mathrm{K}(\sqrt{1-h^2}),\qquad
\mathrm{K}(\kappa_{\rm ell})=\int_0^{\pi/2}\frac{d\beta}{\sqrt{1-\kappa_{\rm ell}^2\sin^2\beta}}.
\end{equation}
Its derivative is strictly negative on $(0,1)$, so the phase-mixing argument gives the individual projection limits. For the common kernel, we have
\begin{equation}\label{eq:square-det}
\det(w_1,w_2)=2\sin(\pi y_1)\sin(\pi y_2)
\bigl(\cos^2(\pi y_2)-\cos^2(\pi y_1)\bigr),
\end{equation}
where joint invariance forces constancy on the four triangles separated by the diagonals. Nonzero normal components of $w_1$ across the open diagonal segments make the constants agree. Appendix~\ref{app:square} gives the orbit and distributional interface verifications.

\subsection{An explicit cellular pair on the unit cube}
On $(0,1)^3$, define
\begin{equation}\label{eq:cube-fields}
\begin{aligned}
w_1(y)&=\begin{pmatrix}-\sin(\pi y_1)\cos(\pi y_2)\\
\cos(\pi y_1)\sin(\pi y_2)\\0\end{pmatrix},\\
w_2(y)&=\begin{pmatrix}0\\-\sin(2\pi y_2)\cos(\pi y_3)\\
2\cos(2\pi y_2)\sin(\pi y_3)\end{pmatrix}.
\end{aligned}
\end{equation}
Both fields are smooth and tangent to the boundary. The first is divergence-free by its planar Hamiltonian representation, while for the second
\[
\partial_{y_2}(w_2)_2+\partial_{y_3}(w_2)_3
=-2\pi\cos(2\pi y_2)\cos(\pi y_3)
+2\pi\cos(2\pi y_2)\cos(\pi y_3)=0.
\]
The factor two in its third component is therefore essential. Nonconstant smooth first integrals are $\sin(\pi y_1)\sin(\pi y_2)$ for $w_1$ and $\sin(2\pi y_2)\sin(\pi y_3)$ for $w_2$. The fields act in overlapping coordinate planes, with two cells in the shared $y_2$ direction for the second field.

The projection limits follow by planar orbit averaging at fixed $y_3$ for $w_1$ and at fixed $y_1$ for $w_2$. On each $y_2$ half-cell, rescaling $\widehat y_2=2y_2$ or $\widehat y_2=2y_2-1$ reduces $w_2$ to the planar field at twice the speed, with the appropriate orientation.

For the common kernel, set $h=\sin(\pi y_1)\sin(\pi y_2)$. Invariance under $w_1$ gives $\theta=G(h,y_3)$. The second invariance yields
\[
-2\pi hr\cos(\pi y_3)\partial_hG
+2(2r-1)\sin(\pi y_3)\partial_{y_3}G=0,
\qquad r=\cos^2(\pi y_2).
\]

Write $z=y_3$. Along a fixed $w_1$-orbit, $h$ and $z$ remain fixed while $r$
varies. Thus the same derivatives $G_h(h,z)$ and $G_z(h,z)$
must satisfy the displayed identity for different values of $r$.
This yields two independent distributional equations, from
which both derivatives vanish, as proved in Appendix~B.

\begin{corollary}[Cellular mixing controllability]\label{cor:cellular}
The square and cube pairs satisfy \eqref{hyp:H1}--\eqref{hyp:H2}. They therefore give \eqref{eq:main-mixing} on every compact $L^2$ family at every $T>0$.
\end{corollary}
\begin{proof}
For each pair, the corresponding appendix proves both individual projection limits and the constant common-kernel property. Their smooth bounded trigonometric extensions have globally Lipschitz flows. Vanishing of the normal components on the faces preserves the square or cube. Thus all hypotheses of Theorem~\ref{thm:criterion} hold. That theorem selects one finite nonnegative switching control for the given compact family, time, and tolerance, proving \eqref{eq:main-mixing}.
\end{proof}

\begin{remark}[First integrals and the scope of the examples]
Each cellular field retains nonconstant smooth first integrals. Their common kernel is constant. The verifications supply finite protocols selected for a compact family and a tolerance. However, they do not establish mixing by fixed dwell times or a fixed periodic protocol.
\end{remark}

\section{Conclusion}

Our results provide a framework for selecting reference
flows whose individual invariant obstructions can be
overcome by switching. The constructions show that this
framework can be realized by two globally smooth fields
on general domains in dimensions two and three.
The resulting protocols guarantee arbitrarily accurate
mixing, but do not quantify the required activation times,
amplitudes, or number of switches. Obtaining such estimates
under practical actuation constraints is a natural next
step toward quantitative mixer design.

\appendix
\section{Extension to positive weighted measures}\label{app:weighted}
This appendix proves Theorem~\ref{thm:weighted-main}. The change of unknown $g=\rho \theta$ turns density transport toward $\rho$ into scalar mixing toward the constant one, provided the fields preserve $\rho\,dx$. We first construct such fields, then apply the projection argument in the weighted Hilbert space. Let $\Om$ be as above and let
\begin{equation}\label{eq:weight}
\rho\in W^{1,\infty}(\Om),\qquad\rho\geq\rho_*>0,\qquad
M_{\rho}=\int_\Om\rho\dd.
\end{equation}
Set $d\mu=\rho\dd$ and $\Hrho=L^2(\Om,d\mu)$. Weighted and ordinary $L^2$ norms are equivalent. For a Lipschitz field preserving $\mu$, write $S_i^{\rho}(t)\theta=\theta\circ\Phi_{b_i}^{-t}$, let $\mathcal I_i^{\rho}$ be its invariant subspace in $\Hrho$, and let $P_i^{\rho}$ be the orthogonal projection onto that subspace. Here \eqref{hyp:H1}--\eqref{hyp:H2} refer to these weighted groups and projections, with convergence in the same space $X$.

\begin{theorem}[Weighted field existence]\label{thm:weighted-fields}
For every $\Om$ and $\rho$ satisfying \eqref{eq:weight}, there are two fields $b_i\in W^{1,\infty}(\Om;\R^d)$ with globally Lipschitz zero extensions such that
\begin{equation}\label{eq:weighted-field-properties}
b_i|_{\partial\Om}=0,\qquad\Div(\rho b_i)=0,\qquad
\Div b_i\in L^\infty(\Om).
\end{equation}
Their flows preserve $\Om$ and $\mu$, $S_i^{\rho}(t)\theta\rightharpoonup P_i^{\rho}\theta$ in $\Hrho$, and their common invariant space consists only of constants. Each field has a nonconstant $H^1$ first integral. The fields depend only on $\Om,\rho$ and fixed construction choices.
\end{theorem}

\subsection{Weighted Jacobians and changes of speed}
\paragraph{Zero extensions of weighted fields.}
Let $N_{\rm num}$ be a globally smooth numerator vanishing off the bounded open set $\Om$, and let $m\in W^{1,\infty}(\Om)$. The locally Lipschitz representative of $v_m=mN_{\rm num}$ has a bounded weak gradient and satisfies
\[
|v_m(x)|\leq C\operatorname{dist}(x,\partial\Om),\qquad
C=\norm{m}_\infty\norm{DN_{\rm num}}_\infty.
\]
It therefore extends continuously by zero. If the segment from $x$ to $y$ lies in $\Om$, integration along it gives $|v_m(x)-v_m(y)|\leq\norm{Dv_m}_\infty|x-y|$. If the segment leaves $\Om$, each endpoint's distance to the boundary is at most $|x-y|$, so $|v_m(x)-v_m(y)|\leq2C|x-y|$. For one endpoint outside $\Om$, the distance bound gives the same conclusion directly. The zero extension is globally Lipschitz. This argument requires no boundary regularity or quasiconvexity and applies to the positive-weight divisions below.

The weighted divergence condition implies
\begin{equation}\label{eq:div-weighted}
\Div b=-b\cdot\nabla\log\rho\in L^\infty(\Om).
\end{equation}
Along each trajectory, the change in the weight compensates exactly for the change in ordinary volume. The Lipschitz flow Jacobian formula expresses this conservation as
\begin{equation}\label{eq:weighted-jacobian}
\rho(\Phi_b^t(x))\det D\Phi_b^t(x)=\rho(x)\qquad\text{a.e.}
\end{equation}
To justify the identity at the stated regularity, the almost-everywhere flow Jacobian $J_t=\det D\Phi_b^t$ satisfies Liouville's equation
\[
\partial_tJ_t=(\Div b)(\Phi_b^t)J_t,\qquad J_0=1.
\]
Use the locally Lipschitz representative of $\rho$. For each fixed time, the flow is bi-Lipschitz and pulls its null set of nondifferentiability back to a null set. Fubini's theorem and the chain rule along absolutely continuous trajectories therefore give
\[
\partial_t\rho(\Phi_b^t(x))
=\nabla\rho(\Phi_b^t(x))\cdot b(\Phi_b^t(x))
\quad\text{for a.e. }(t,x).
\]
Combining this with Liouville's equation gives
\[
\partial_t\bigl(\rho(\Phi_b^t)J_t\bigr)
=\bigl(b\cdot\nabla\rho+\rho\Div b\bigr)(\Phi_b^t)J_t=0.
\]
These equalities hold for almost every initial point and time, and integration proves \eqref{eq:weighted-jacobian}. For a test $\varphi_0$, change of variables then gives $\int \varphi_0(\Phi_b^t(x))\rho(x)\,dx=\int \varphi_0(y)\rho(y)\,dy$. Thus the flow preserves $\mu$ and the scalar group is unitary in $\Hrho$. The Jacobian and its reciprocal lie between the ratios of the positive lower and upper bounds on $\rho$. Since the zero extension fixes every point outside $\Om$, invertibility and uniqueness of the global Lipschitz flow also imply $\Phi_b^t(\Om)=\Om$ for positive and negative times.

If $a$ is Lipschitz, $c\in W^{1,\infty}$ is positive with bounded inverse, and $\theta\in L^2$, then
\begin{equation}\label{eq:speed-invariants}
(ca)\cdot\nabla \theta=0\quad\Longleftrightarrow\quad
a\cdot\nabla \theta=0\qquad\text{in distributions}.
\end{equation}
With the nonconservative convention from Section~\ref{sec:mechanism}, $a\cdot\nabla \theta$ belongs to $H^{-1}_{\mathrm{loc}}$. Multiplication by $c^{\pm1}$ is bounded on compactly supported $H^1$ tests. More explicitly, for a smooth compactly supported $\varphi$,
\[
\ip{(ca)\cdot\nabla \theta}{\varphi}
=-\int \theta\,\Div(ca\varphi)\,dx
=\ip{a\cdot\nabla \theta}{c\varphi}.
\]
The last pairing is legitimate by the $H^{-1}$--$H^1$ duality just described. Applying the same identity with $c^{-1}$ proves both directions of \eqref{eq:speed-invariants}. The invariant-space identification in Section~\ref{sec:mechanism} then shows that positive changes of speed preserve invariant functions, although their orthogonal projections can depend on the invariant measure and their projection limits require a separate frequency choice.

\subsection{The weighted planar pair}
\begin{lemma}[Weighted planar projection limits]\label{lem:weighted-planar}
For the two Morse stream functions of Lemma~\ref{lem:Morse} on a connected planar domain, there are $\lambda_1,\lambda_2>0$ for which
\begin{equation}\label{eq:weighted-planar}
b_i=\rho^{-1}e^{\lambda_i\psi_i}\nabla^\perp\psi_i
\end{equation}
satisfy all conclusions of Theorem~\ref{thm:weighted-fields} in dimension two.
\end{lemma}
\begin{proof}
The smooth flat numerators and $\rho^{-1}\in W^{1,\infty}$ give Lipschitz fields with zero boundary trace and globally Lipschitz zero extensions by the preceding argument. Their flows fix the complement and preserve $\Om$ by uniqueness. Weighted divergence vanishes directly, and \eqref{eq:div-weighted} gives the divergence regularity.

The regular annuli in Lemma~\ref{lem:planar-pair} cover the domain up to a null set. For $\wh b_i=\rho^{-1}\nabla^\perp\psi_i$, the period is
\begin{equation}\label{eq:weighted-planar-period}
\wh{\mathcal{T}}_{\rho,i}(h)=\int_{C_h}\frac{\rho(x)}{|\nabla\psi_i(x)|}\,d\ell.
\end{equation}
It is positive and locally Lipschitz on every regular interval: a smooth parameterization of the compact circles writes the integral over a fixed parameter circle, with a locally Lipschitz integrand. Its weak derivative exists almost everywhere. The level-set countability argument in Lemma~\ref{lem:planar-pair}, applied to the measurable ratio $\wh{\mathcal{T}}_{\rho,i}'/\wh{\mathcal{T}}_{\rho,i}$ on countably many annuli and finite-measure exhaustion sets, permits $\lambda_i>0$ for which
\[
\omega_{\rho,i}'=\omega_{\rho,i}\left(\lambda_i-\frac{\wh{\mathcal{T}}_{\rho,i}'}{\wh{\mathcal{T}}_{\rho,i}}\right)\neq0
\quad\text{a.e.},\qquad
\omega_{\rho,i}=\frac{e^{\lambda_i h}}{\wh{\mathcal{T}}_{\rho,i}(h)}.
\]

The weighted travel-time coordinates remain valid at this regularity. On one annulus let $\Xi_0(h,\vartheta_0)$ be smooth normalized travel-time coordinates for $\nabla^\perp\psi_i$, with period $\mathcal{T}_0(h)$. Set
\[
m(h,\vartheta_0)=\rho(\Xi_0(h,\vartheta_0)),\qquad
\overline m(h)=\int_0^1m(h,a)\,da,
\qquad
\vartheta=\frac{\int_0^{\vartheta_0} m(h,a)\,da}{\overline m(h)}.
\]
Then $\wh{\mathcal{T}}_{\rho,i}=\mathcal{T}_0\overline m$ and $\partial_{\vartheta_0}\vartheta=m/\overline m>0$. On compact parameter sets this phase change and its inverse are Lipschitz, since $m$ is locally Lipschitz and bounded above and below by positive constants. Changing the angular variable in $d\mu=mT_0\,dh\,d\vartheta_0$ gives
\[
d\mu=\wh{\mathcal{T}}_{\rho,i}(h)\,dh\,d\vartheta,\qquad
\dot\vartheta=\frac{e^{\lambda_i h}}{\wh{\mathcal{T}}_{\rho,i}(h)}=\omega_{\rho,i}(h)
\quad\text{for }b_i.
\]
Thus the group is phase translation. Its invariant functions are phase independent, and the difference from phase averaging is orthogonal to them with this measure. Hence the weighted invariant projection is phase averaging.

For Fourier coefficients $\widehat{\theta}_\ell,\widehat{\varphi}_\ell$, the correlation amplitude is $a_\ell=\wh{\mathcal{T}}_{\rho,i} \widehat{\theta}_\ell\overline{\widehat{\varphi}_\ell}$ and
\[
\int|a_\ell|\,dh
\leq\left(\int\wh{\mathcal{T}}_{\rho,i}|\widehat{\theta}_\ell|^2\,dh\right)^{1/2}
\left(\int\wh{\mathcal{T}}_{\rho,i}|\widehat{\varphi}_\ell|^2\,dh\right)^{1/2}.
\]
It is therefore integrable. The auxiliary phase-mixing lemma gives decay of every nonzero mode. The annular truncation and Fourier density argument of Lemma~\ref{lem:planar-pair} applies with the positive locally Lipschitz density $\wh{\mathcal{T}}_{\rho,i}$, which is bounded above and below on compact level intervals. Weighted unitarity and projection contractivity extend the limit to every datum and test in $\Hrho$. For $\varphi\in L^2(dx)$, the test $\varphi/\rho$ belongs to $\Hrho$, and
\[
\int(S_i^{\rho}(t)\theta-P_i^{\rho}\theta)\overline{\varphi}\,dx
=\ip{S_i^{\rho}(t)\theta-P_i^{\rho}\theta}{\varphi/\rho}_{\Hrho}\longrightarrow0.
\]
Thus the same limit is weak in ordinary $L^2$, and compact embedding gives convergence in $X$.

The planar common-kernel argument uses only the orbit directions $\nabla^\perp\psi_i$. Equation~\eqref{eq:speed-invariants} gives the same constant common kernel for the weighted pair. The first integrals are the nonconstant smooth functions $\psi_i$.
\end{proof}

\subsection{Weighted slice periods and the three-dimensional pair}
\begin{lemma}[Weighted slice projection limits]\label{lem:weighted-slice}
Let $\psi$ be the function from Lemma~\ref{lem:slice} and put $Z_0=(-\partial_2\psi,\partial_1\psi,0)$. For any positive $\sigma\in W^{1,\infty}(\Om)$ bounded away from zero, there is a countable set $E_\sigma\subset\R$ such that every $\nu\notin E_\sigma$ gives a field
\begin{equation}\label{eq:weighted-slice}
a_{\sigma,\nu}=\sigma^{-1}e^{\nu\psi}Z_0
\end{equation}
whose transport converges weakly in $L^2(\sigma\dd)$ to its invariant projection, and strongly in $X$. The field is Lipschitz, vanishes on the boundary, and preserves $\sigma\dd$.
\end{lemma}
\begin{proof}
The regular circles and countable family charts of Lemma~\ref{lem:slice} are independent of the speed. On such a family the period before the exponential factor is
\begin{equation}\label{eq:weighted-slice-period}
\wh{\mathcal{T}}_\sigma(h,z)=\oint_{\{\psi_z=h\}\,\mathrm{component}}
\frac{\sigma(x_1,x_2,z)}{|\nabla_{x_1,x_2}\psi_z|}\,d\ell.
\end{equation}
It is positive and locally Lipschitz in $(h,z)$. Indeed, a smooth parameterization $\gamma(h,z,a)$ of the compact circle and its nearby circles rewrites the integral on a fixed compact parameter interval, with integrand $\sigma(\gamma)$ times a smooth factor. This integrand is locally Lipschitz, so the period has bounded weak first derivatives on compact parameter sets.

Apply the angular reparameterization from Lemma~\ref{lem:weighted-planar} to a smooth family chart $\Xi_0(h,z,\vartheta_0)$, now with $m(h,z,\vartheta_0)=\sigma(\Xi_0(h,z,\vartheta_0))$. The phase change and its inverse are locally Lipschitz. Normalized weighted travel time therefore gives
\begin{equation}\label{eq:weighted-slice-angle}
\sigma\dd=\wh{\mathcal{T}}_\sigma(h,z)\,dh\,dz\,d\vartheta,\qquad
a_{\sigma,\nu}\cdot\nabla
=\frac{e^{\nu h}}{\wh{\mathcal{T}}_\sigma(h,z)}\partial_\vartheta.
\end{equation}
The identities hold almost everywhere by the same one-dimensional angular change of variables on each fixed slice. Let $E_\sigma$ be the union, over the countable family charts and finite-measure exhaustion sets, of the values at which the measurable ratio $(\partial_h\wh{\mathcal{T}}_\sigma)/\wh{\mathcal{T}}_\sigma$ has a positive-measure level set. This set is countable. For $\nu\notin E_\sigma$, the angular frequency satisfies
\[
\partial_h\!\left(\frac{e^{\nu h}}{\wh{\mathcal{T}}_\sigma}\right)
=\frac{e^{\nu h}}{\wh{\mathcal{T}}_\sigma}
\left(\nu-\frac{\partial_h\wh{\mathcal{T}}_\sigma}{\wh{\mathcal{T}}_\sigma}\right)\neq0
\quad\text{a.e.}
\]
Use the disjoint invariant pieces of Lemma~\ref{lem:slice}, which remain invariant because the new field changes only the speed along the same circles. For Fourier coefficients, the amplitudes $\wh{\mathcal{T}}_\sigma \widehat{\theta}_\ell\overline{\widehat{\varphi}_\ell}$, extended by zero off the assigned parameter piece, are $L^1$ by Cauchy--Schwarz. The frequency is locally Lipschitz, and Fubini gives a nonzero $h$ derivative almost everywhere for almost every fixed $z$. The auxiliary phase-mixing lemma applies on those slices, and the integrable bound $\int|a_\ell(h,z)|\,dh$ justifies dominated convergence in $z$. The invariant-piece truncation and Fourier density argument of Lemma~\ref{lem:slice}, now with the positive locally Lipschitz density $\wh{\mathcal{T}}_\sigma$, extends the limit to arbitrary weighted $L^2$ data and tests. Orthogonality to phase-independent functions identifies the limit as the invariant projection. Testing with $\varphi/\sigma$ gives the ordinary weak $L^2$ limit as in Lemma~\ref{lem:weighted-planar} and compact embedding then gives convergence in $X$.

Finally, $\Div(\sigma a_{\sigma,\nu})=0$. The smooth numerator is flat on the complement, and division by the positive $W^{1,\infty}$ weight gives a bounded Lipschitz field with zero trace. Its zero extension is globally Lipschitz by Section~\ref{app:weighted}. Its flow fixes the complement, preserves the domain and weighted measure, and has bounded divergence by \eqref{eq:div-weighted} with $\sigma$ in place of $\rho$.
\end{proof}

\begin{theorem}[Two weighted drift fields on every three-dimensional domain]\label{thm:weighted-three}
Let $\Om\subset\R^3$ be bounded, connected, and Lipschitz, and let $\rho$ satisfy \eqref{eq:weight}. There are two time-independent drift fields $b_i\in W^{1,\infty}(\Om;\R^3)$ satisfying \eqref{eq:weighted-field-properties} and the weighted conditions \eqref{hyp:H1}--\eqref{hyp:H2}. They vanish on the boundary and depend only on the domain, target, and fixed construction choices.
\end{theorem}
\begin{proof}

A volume-preserving conjugacy need not preserve a nonconstant
weight. We therefore first choose the conjugacy to obtain
the common-kernel condition. We then compose the weight with
this conjugacy and choose a new exponential speed factor so
that the second transport converges weakly to its invariant
projection. This speed adjustment leaves the common
invariants unchanged.

Fix $\psi,Z_0$ as above. Choose $\lambda>0$ outside $E_\rho$ and set
\[
Z=e^{\lambda\psi}Z_0,\qquad b_1=\rho^{-1}Z.
\]
The field $Z$ is globally smooth and divergence-free, and its interior zero set is the closed embedded curve $\mathcal{Z}$ in \eqref{eq:zero-curve}. Lemma~\ref{lem:conjugate} gives a volume-preserving $\Psi$, equal to the identity off $\Om$, such that $Z$ and $\Psi_*Z$ have only constant common invariants. No derivatives of $\rho$ enter that lemma.

After fixing $\Psi$, define
\begin{equation}\label{eq:conjugated-weight}
\sigma=\rho\circ\Psi,\qquad \phi=\psi\circ\Psi^{-1}.
\end{equation}
The Sobolev chain rule gives $\sigma\in W^{1,\infty}$, since $D\sigma=(D\rho\circ\Psi)D\Psi$ almost everywhere and both factors are bounded on $\Om$. Positivity and the lower bound are unchanged by composition. Since $E_\sigma$ is countable, there is $\beta>0$ with $\lambda+\beta\notin E_\sigma$. Define
\begin{equation}\label{eq:weighted-three-pair}
b_1=\rho^{-1}e^{\lambda\psi}Z_0,\qquad
b_2=\rho^{-1}e^{\beta\phi}\Psi_*Z.
\end{equation}
The order of choices is $\psi,\lambda,Z,\Psi,\sigma,\beta$. In particular the frequency choice for the second field is made after its conjugacy and weight have been fixed.

The first field has \eqref{hyp:H1} by Lemma~\ref{lem:weighted-slice}. To verify the second, use $y$ for the reference point and $x=\Psi(y)$ for its image. Then $\sigma(y)=\rho(x)$, $\phi(x)=\psi(y)$, and
\[
\begin{aligned}
(\Psi_*a_{\sigma,\lambda+\beta})(x)
&=D\Psi(y)\,\sigma(y)^{-1}e^{(\lambda+\beta)\psi(y)}Z_0(y)\\
&=\rho(x)^{-1}e^{\beta\phi(x)}(\Psi_*Z)(x)=b_2(x).
\end{aligned}
\]
Change of variables using $\det D\Psi=1$ likewise gives
\begin{equation}\label{eq:weighted-conjugacy}
b_2=\Psi_*a_{\sigma,\lambda+\beta},\qquad
\Psi_*(\sigma(y)\,dy)=\rho(x)\,dx.
\end{equation}
Consequently $U\theta=\theta\circ\Psi^{-1}$ is unitary from $L^2(\Om,\sigma(y)\,dy)$ to $\Hrho=L^2(\Om,\rho(x)\,dx)$, and
\[
S_2^{\rho}(s)=US_{\sigma,\lambda+\beta}(s)U^{-1},\qquad
P_2^{\rho}=UP_{\sigma,\lambda+\beta}U^{-1}.
\]
For $f,\varphi\in\Hrho$, the correlation of $(S_2^{\rho}(s)-P_2^{\rho})f$ with $\varphi$ equals the correlation of $(S_{\sigma,\lambda+\beta}(s)-P_{\sigma,\lambda+\beta})U^{-1}f$ with $U^{-1}\varphi$ in $L^2(\sigma\dd)$ and tends to zero. Conversion to ordinary weak $L^2$ and compact embedding give \eqref{hyp:H1} for $b_2$.

The fields $b_1,b_2$ are positive Lipschitz multiples of $Z,\Psi_*Z$. By \eqref{eq:speed-invariants}, their common invariants are those of the smooth pair, hence only constants. The numerators in \eqref{eq:weighted-three-pair} are smooth and flat on the complement, so both fields have globally Lipschitz zero extensions and vanish on the boundary. Since $\phi$ is a first integral of $\Psi_*Z$,
\[
\Div(\rho b_1)=0,\qquad
\Div(\rho b_2)=\beta e^{\beta\phi}(\Psi_*Z)\cdot\nabla\phi=0.
\]
Equation~\eqref{eq:div-weighted} gives the remaining divergence regularity. All choices are independent of the terminal time, tolerance, and initial family.
\end{proof}

\begin{proof}[Proof of Theorem~\ref{thm:weighted-fields}]
Lemma~\ref{lem:weighted-planar} gives all assertions in dimension two. In dimension three, Theorem~\ref{thm:weighted-three} gives the field regularity, weighted divergence, individual projection limits, and constant common kernel. The first integrals are $\psi$ and $\psi\circ\Psi^{-1}$, as in Theorem~\ref{thm:three-pair}. Multiplying the fields by the positive factors in \eqref{eq:weighted-three-pair} preserves their first-integral equations. These functions are smooth on the compact closure, hence in $H^1(\Om)$, and their nonconstancy is unchanged by the diffeomorphism. This supplies every assertion of Theorem~\ref{thm:weighted-fields}.
\end{proof}

\subsection{Compact-family transport for a prescribed density}
\begin{proposition}[Weighted compact-family mixing]\label{prop: weighted-compact}
Let $b_1,b_2$ be the pair of Theorem~\ref{thm:weighted-fields}. For every compact $\mathcal{K}\subset\Hrho$ and $\zeta>0$ there is a finite alternating product $S^{\rho}$ of positive-time transports with
\begin{equation}\label{eq:weighted-compact}
\sup_{\theta\in \mathcal{K}}\norm{S^{\rho}\theta-P_0^\rho \theta}_X<\zeta,\qquad
P_0^\rho \theta=\frac1{M_{\rho}}\int_\Om \theta\rho\dd.
\end{equation}
Consequently, for every compact $\mathcal{A}\subset L^2(\Om)$ whose elements have mass $M_{\rho}$ and every $\gamma>0$, one finite pure-continuity protocol satisfies
\begin{equation}\label{eq:density-compact}
\sup_{f\in \mathcal{A}}\norm{\mathcal{C}_{\rho}f-\rho}_X<\gamma.
\end{equation}
Its density transport is $\mathcal{C}_{\rho}=R_{\rho}S^{\rho}Q_{\rho}$, where $Q_{\rho}f=f/\rho$ and $R_{\rho}\theta=\rho \theta$.
\end{proposition}
\begin{proof}
We check each ingredient of the realization argument in the weighted space. If $\iota_\rho:\Hrho\to X$ denotes the embedding, then $\norm{\iota_\rho}\leq\norm\iota/\sqrt{\rho_*}$ because $\norm \theta_2\leq\rho_*^{-1/2}\norm \theta_{\Hrho}$. The groups are unitary and the projections are contractions in $\Hrho$, so
\[
\norm{S_i^{\rho}(s)-P_i^{\rho}}_{\Hrho\to X}\leq2\norm{\iota_\rho}
\qquad(s\geq0).
\]
This is the uniform bound needed for the weighted finite-net argument. Each finite-time scalar transport also acts boundedly on $X$. Ordinary duality and \eqref{eq:weighted-jacobian} give the test transformation
\[
\varphi\longmapsto(\varphi\circ\Phi_{b_i}^s)\det D\Phi_{b_i}^s
=(\varphi\circ\Phi_{b_i}^s)\frac{\rho}{\rho\circ\Phi_{b_i}^s}.
\]
The bounds on the forward and inverse Jacobians control the $L^2$ norms under composition.  The Sobolev chain rule controls the gradient by the finite Lipschitz constant of $\Phi_{b_i}^s$. The factor $\rho/(\rho\circ\Phi_{b_i}^s)$ belongs to $W^{1,\infty}(\Om)$ with bounded norm for this fixed $s$, using only $\rho,\rho^{-1}\in W^{1,\infty}$. Product differentiation therefore proves boundedness of this test transformation on $H^1$, hence of $S_i^{\rho}(s)$ on $X$. No derivative of $\Div b_i$ is needed.

For a fixed finite product of projections, each intermediate
image of $\mathcal K$ is compact in $\Hrho$.
The preceding estimate therefore allows each projection to be
approximated uniformly on the corresponding intermediate set
by a sufficiently long transport segment. We choose the
activation times in reverse order, so that the amplification
by all subsequent transports is known when each approximation
tolerance is set. This proves the weighted counterpart of
Lemma~\ref{lem:realization}.

The von Neumann alternating-projection
theorem~\cite{vonNeumann,Halperin}, used in
Proposition~\ref{prop:compact-mixing}, applies in the Hilbert
space $\Hrho$. The common invariant space consists only of
constants, and its weighted orthogonal projection is
$P_0^\rho$. A finite-net argument makes convergence of the
projection products uniform on $\mathcal K$. Approximating
a sufficiently long projection product by finitely many
transport segments then proves \eqref{eq:weighted-compact}.

For the density conclusion, $Q_{\rho}$ converts a density into the ratio $\theta=f/\rho$, scalar transport $S^{\rho}$ mixes that ratio, and $R_{\rho}$ converts it back by multiplication with $\rho$. Multiplication by $\rho^{\pm1}$ is bounded on $H^1$ by the product rule and hence on $X$ by duality. The map $Q_{\rho}:L^2(dx)\to\Hrho$ is bounded since $\norm{Q_{\rho}f}_{\Hrho}^2=\int|f|^2/\rho\,dx\leq\rho_*^{-1}\norm f_2^2$. Thus $Q_{\rho}\mathcal{A}$ is compact. For $f\in \mathcal{A}$,
\[
P_0^\rho Q_{\rho}f=\frac1{M_{\rho}}\int_\Om(f/\rho)\rho\,dx=1,
\qquad R_{\rho}P_0^\rho Q_{\rho}f=\rho.
\]
Put $C_\rho=\max\{1,\norm{R_{\rho}}_{X\to X}\}$. Apply \eqref{eq:weighted-compact} on $Q_{\rho}\mathcal{A}$ with tolerance $\gamma/C_\rho$. The selected $S^{\rho}$ then satisfies
\[
\norm{R_{\rho}S^{\rho}Q_{\rho}f-\rho}_X
\leq C_\rho\norm{S^{\rho}Q_{\rho}f-P_0^\rho Q_{\rho}f}_X<\gamma
\qquad(f\in \mathcal{A}).
\]
Finally, for $v=u_1b_1+u_2b_2$ and $g=\rho \theta$, the distributional product rule gives
\[
\partial_tg+\Div(vg)
=\rho(\partial_t\theta+v\cdot\nabla \theta)+\theta\Div(\rho v)
=\rho(\partial_t\theta+v\cdot\nabla \theta).
\]
The identity follows in distributions by testing and the Sobolev product rule, since $\rho\in W^{1,\infty}$, $v$ is Lipschitz on each activation interval, and $\theta\in L^2$. This proves that $R_{\rho}S^{\rho}Q_{\rho}$ is the continuity-equation transport and completes \eqref{eq:density-compact}.
\end{proof}

\begin{proof}[Proof of Theorem~\ref{thm:weighted-main}]
Theorem~\ref{thm:weighted-fields} supplies fields chosen
independently of the initial family, terminal time, and
tolerance. For a scalar family $\mathcal K$, apply
\eqref{eq:weighted-compact} with $\zeta=\eps$.
For a density family $\mathcal A$, apply
\eqref{eq:density-compact} with $\gamma=\eps$.
The amplitude-rescaling argument of
Corollary~\ref{cor:time} realizes each selected finite
product at the prescribed terminal time $T$, using
nonnegative amplitudes and activating one field at a time.

For constant $\rho$, use the incompressible pair of
Theorem~\ref{thm:main}. It preserves $\rho\,dx$, and
multiplying the measure by a positive constant leaves
its invariant projections unchanged. The same argument
therefore gives both control conclusions.
\end{proof}

\begin{remark}[What changes with the weight]
The weighted fields depend on the prescribed $\rho$.
They preserve $\rho\dd$ and generally have nonzero
ordinary divergence. By comparison, the incompressible
fields of Theorem~\ref{thm:main} depend only on the domain
and preserve Lebesgue measure.
\end{remark}

\section{Detailed cellular verifications}\label{app:cellular}
This appendix completes the checks for Section~\ref{sec:examples} and records their behavior under suitably regular volume-preserving conjugacy.

\subsection{Verification of the square cellular pair}\label{app:square}
\subsubsection{The asymptotic projection property}
The individual projection limits follow from the quantitative
cellular mixing estimates of
Bru\`e, Coti Zelati, and Marconi~\cite[Theorem~3]{BCM},
after rescaling and an $L^2$ density argument.
For completeness, we give a direct qualitative proof.
\begin{lemma}\label{lem:square-H1}
The fields \eqref{eq:square-fields} satisfy \eqref{hyp:H1}.
\end{lemma}
\begin{proof}
First, we work on one cell. Rescaling and reflection reduce the others to the same argument, possibly with reversed orientation. Apart from the center and separatrix, use
\begin{equation}\label{eq:cell-label}
h=|\sin(k\pi y_1)\sin(k\pi y_2)|\in(0,1)
\end{equation}
and normalized travel time $\vartheta\in\R/\Z$. The flow is $(h,\vartheta)\mapsto(h,\vartheta+s/\mathcal{T}_k(h))$, up to orientation. To verify \eqref{eq:square-period}, a quarter-period is
\begin{equation}\label{eq:quarter-period}
\frac1{k\pi}\int_h^1\frac{dz}{\sqrt{(1-z^2)(z^2-h^2)}}.
\end{equation}
On the chosen reference cell, the characteristic equation for $z=\sin(k\pi y_1)$ and the identity $\sin(k\pi y_2)=h/z$ give
\[
|\dot z|=k\pi\sqrt{(1-z^2)(z^2-h^2)}.
\]
The coordinate runs monotonically from $h$ to $1$ on a quarter orbit, proving \eqref{eq:quarter-period}. Set $z^2=h^2+(1-h^2)\sin^2\beta$. Its Jacobian cancels the two square-root factors and leaves $d\beta/\sqrt{h^2+(1-h^2)\sin^2\beta}$. Replacing $\beta$ by $\pi/2-\beta$ gives $\mathrm{K}(\sqrt{1-h^2})$, and four quarters prove \eqref{eq:square-period}.

Differentiation on compact subintervals of $0<\kappa_{\rm ell}<1$ is justified by dominated convergence and gives
\[
\mathrm{K}'(\kappa_{\rm ell})=\int_0^{\pi/2}\frac{\kappa_{\rm ell}\sin^2\beta}{(1-\kappa_{\rm ell}^2\sin^2\beta)^{3/2}}\,d\beta>0.
\]
Since $d\sqrt{1-h^2}/dh=-h/\sqrt{1-h^2}<0$, it follows that $\mathcal{T}_k'(h)<0$. Therefore $\omega_k'= -\mathcal{T}_k'/\mathcal{T}_k^2>0$ for $0<h<1$.

Coarea gives
\begin{equation}\label{eq:cell-measure}
dy=\frac{\mathcal{T}_k(h)}{k\pi}\,dh\,d\vartheta.
\end{equation}
Indeed, the speed is $|\nabla h|/(k\pi)$, so arclength divided by $|\nabla h|$ equals travel time divided by $k\pi$. The density is independent of phase. Invariants are precisely the phase-independent functions, and $P_k$ is phase averaging on each cell.

For finite phase Fourier expansions with compact regular cutoffs $a\leq h\leq b$, correlations of $(S_k(s)-P_k)\theta$ with a test function are finite sums of
\begin{equation}\label{eq:cell-correlation}
\int_a^b a_\ell(h)e^{\pm2\pi i\ell s\omega_k(h)}\,dh,
\qquad\ell\neq0,\quad a_\ell\in L^1(a,b).
\end{equation}
The auxiliary phase-mixing lemma makes these integrals tend to zero for either orientation. The center is a point and the separatrix is a finite collection of cell edges, so both have zero area. Cutoffs exhausting $0<h<1$ remove arbitrarily small $L^2$ tails. On retained compact intervals, $\mathcal{T}_k/(k\pi)$ is bounded above and below.  Angular Fourier approximation and coefficient approximation are therefore dense, as in Lemma~\ref{lem:planar-pair}. The uniform bound $\norm{S_k(s)-P_k}_{2\to2}\leq2$ extends the correlation limit to arbitrary data and tests. Summing over the finitely many invariant cells gives $S_k(s)\theta\rightharpoonup P_k\theta$ on the square. Compact embedding yields \eqref{hyp:H1}. Quantitative estimates for related cellular mechanisms appear in~\cite{BCM}.
\end{proof}

\subsubsection{The common-kernel property}
The following lemma was established in Hu, Lai, and Wu~\cite{HLW}. We include a proof here for completeness.

\begin{lemma}\label{lem:square-H2}
The fields \eqref{eq:square-fields} satisfy \eqref{hyp:H2}.
\end{lemma}
\begin{proof}
The determinant is \eqref{eq:square-det}. In the interior it vanishes only on
\[
\Sigma=\{y_1=y_2\}\cup\{y_1+y_2=1\}.
\]
If $\theta\in \mathcal{I}_1\cap \mathcal{I}_2$, invert the smooth coefficient matrix locally on $\Om\setminus\Sigma$ to obtain $\nabla \theta=0$ distributionally. Thus $\theta$ is constant on each of the four triangular components. The constants agree across adjacent triangles because
\begin{align}
w_1(a,a)\cdot(1,-1)&=-2\sin(\pi a)\cos(\pi a),\label{eq:diag-normal1}\\
w_1(a,1-a)\cdot(1,1)&=2\sin(\pi a)\cos(\pi a).\label{eq:diag-normal2}
\end{align}
These normal components are nonzero on the open diagonal segments away from their intersection. More explicitly, near a point of one such segment write $\theta=c_+$ and $c_-$ on its two sides, and let $n$ point from the minus to the plus side. The distributional derivative of this piecewise constant function gives
\[
w_1\cdot\nabla \theta=(c_+-c_-)(w_1\cdot n)\,
\mathcal H^1\!\restriction_{\Sigma}
\]
on that neighborhood. Testing near a point where the normal component is nonzero forces $c_+=c_-$. Adjacency across the four open diagonal segments connects all four triangles, so every constant agrees. The diagonals and their intersection have zero area, hence $\theta$ is that constant almost everywhere on the square.
\end{proof}

\subsection{Verification of the cube cellular pair}\label{app:cube}
The cube pair acts on overlapping coordinate planes. The projection limits follow by treating the unused coordinate as a parameter. For the common kernel, the first invariance reduces a scalar to two orbit labels. Varying position along the same first-field orbit then turns the second invariance into two independent equations for those labels.

\begin{lemma}[Mixing to invariant projections in dimension three]\label{lem:cube-H1}
The pair \eqref{eq:cube-fields} satisfies \eqref{hyp:H1}.
\end{lemma}
\begin{proof}
For $w_1$, the coordinate $y_3$ is fixed and the planar motion is the $k=1$ field in \eqref{eq:square-fields}. For product data $\theta=f_{\rm pl}(y_1,y_2)f_\perp(y_3)$ and a product test $\varphi=\varphi_{\rm pl}(y_1,y_2)\varphi_\perp(y_3)$,
\[
\ip{S_1(s)\theta}{\varphi}
=\ip{S_{\mathrm{pl}}(s)f_{\rm pl}}{\varphi_{\rm pl}}_{L^2((0,1)^2)}
\ip{f_\perp}{\varphi_\perp}_{L^2(0,1)}
\longrightarrow\ip{P_{\mathrm{pl}}f_{\rm pl}}{\varphi_{\rm pl}}\ip{f_\perp}{\varphi_\perp}.
\]
Finite linear combinations of product functions are dense in $L^2((0,1)^3)$. The product group is unitary and $P_{\mathrm{pl}}\otimes\mathrm{Id}$ is a contraction, so approximation extends this weak limit to arbitrary data and tests. Invariance is phase independence on each planar orbit at fixed $y_3$, which identifies this tensor projection as $P_1$.

For $w_2$, the coordinate $y_1$ is fixed. On $0<y_2<1/2$, put $\widehat y_2=2y_2$, $\widehat y_3=y_3$. The characteristic equations become
\begin{equation}\label{eq:cube-rescale}
\dot{\widehat y}_2=-2\sin(\pi \widehat y_2)\cos(\pi \widehat y_3),\qquad
\dot{\widehat y}_3=2\cos(\pi \widehat y_2)\sin(\pi \widehat y_3).
\end{equation}
This is the $k=1$ planar field at twice the speed. On the upper cell, $\widehat y_2=2y_2-1$ gives the same equations with the opposite sign. Both half-cells are invariant, since their separating plane is invariant and the flow is Lipschitz. The affine change has constant Jacobian $1/2$, which does not change orbit averaging or weak convergence. The planar proof applies to either sign in the phase exponent, and a factor two in speed only rescales time. The separating plane has zero volume. Applying the product-data argument with $y_1$ fixed on each half-cell, and summing the two weak limits, gives convergence to the orbit-averaging projection $P_2$. Compact embedding on the cube upgrades both weak limits to \eqref{hyp:H1}.
\end{proof}

\begin{lemma}[Only constants are common invariants in dimension three]\label{lem:cube-H2}
The pair \eqref{eq:cube-fields} satisfies \eqref{hyp:H2}.
\end{lemma}
\begin{proof}
Let $\theta\in \mathcal{I}_1\cap \mathcal{I}_2$ and set
\begin{equation}\label{eq:cube-label}
h=\sin(\pi y_1)\sin(\pi y_2)\in(0,1).
\end{equation}
For $0<h<1$, the planar level curve is one closed orbit. Indeed, on $\arcsin(h)/\pi\leq y_2\leq1-\arcsin(h)/\pi$ it consists of the graphs
\[
y_1=\frac1\pi\arcsin\!\left(\frac h{\sin(\pi y_2)}\right)
\quad\text{and}\quad
y_1=1-\frac1\pi\arcsin\!\left(\frac h{\sin(\pi y_2)}\right).
\]
They join at both endpoints into a regular closed curve and the only interior critical level is $h=1$. The field is nonzero on each regular curve and hence traverses it as one orbit. Invariance under $w_1$, using the action--angle coordinates in Lemma~\ref{lem:square-H1}, gives
\begin{equation}\label{eq:cube-G}
\theta(y_1,y_2,y_3)=G(h,y_3)\qquad\text{a.e.}
\end{equation}
Write $z=y_3$. The measure identity \eqref{eq:cell-measure} with $k=1$ yields
\[
\norm \theta_2^2=\int_0^1\int_0^1 |G(h,z)|^2\frac{\mathcal{T}_1(h)}\pi\,dh\,dz.
\]
On each compact interval $0<a<h<b<1$, the orbit-measure density is positive and bounded above and below. Thus $G\in L^2_{\mathrm{loc}}$ in $(h,y_3)$, which justifies all subsequent distributional tests. The excluded center line has zero volume.

Set  $r=\cos^2(\pi y_2)$. Direct calculation gives
\begin{equation}\label{eq:cube-derivatives}
w_2\cdot\nabla h=-2\pi hr\cos(\pi z),\qquad
(w_2)_3=2(2r-1)\sin(\pi z).
\end{equation}
We justify the second invariance in coordinates, since $G$ need not have classical derivatives. Fix $0<a<b<1$ and choose an interval $J\subset(0,1/2)$ with $\sin(\pi \upsilon)>b$ on $J$. On the branch $0<y_1<1/2$, the coordinates $(h,\upsilon,z)$, $\upsilon=y_2$, have inverse
\begin{equation}\label{eq:cube-inverse}
y_1=\frac1\pi\arcsin\!\left(\frac h{\sin(\pi \upsilon)}\right),\qquad
y_2=\upsilon,\qquad y_3=z,
\end{equation}
on $\mathcal O_{\rm cell}=(a,b)\times J\times(0,1)$. The volume element is $j(h,\upsilon)\,dh\,d\upsilon\,dz$, where
\begin{equation}\label{eq:cube-jacobian}
j(h,\upsilon)=\frac1{\pi\sqrt{\sin^2(\pi \upsilon)-h^2}}.
\end{equation}
This is smooth and positive on $\mathcal O_{\rm cell}$. The coordinate components of $w_2$ are
\begin{equation}\label{eq:cube-beta}
\begin{aligned}
v_{\rm cell}^{h}&=-2\pi hr(\upsilon)\cos(\pi z),&
v_{\rm cell}^{\upsilon}&=-\sin(2\pi \upsilon)\cos(\pi z),\\
v_{\rm cell}^{z}&=2(2r(\upsilon)-1)\sin(\pi z),&
r(\upsilon)&=\cos^2(\pi \upsilon).
\end{aligned}
\end{equation}
Incompressibility and change of variables give $\Div_{h,\upsilon,z}(j\mathbf v_{\rm cell})=0$. More explicitly, applying the physical divergence identity to compactly supported tests in the coordinate patch gives $\int_{\mathcal O_{\rm cell}}j\mathbf v_{\rm cell}\cdot\nabla\varphi=0$, which is exactly this weighted identity.

Weak invariance becomes
\begin{equation}\label{eq:cube-weak}
\int_{\mathcal O_{\rm cell}} G(h,z)j(h,\upsilon)\mathbf v_{\rm cell}\cdot\nabla\varphi\,dh\,d\upsilon\,dz=0.
\end{equation}
Take $\varphi=\varphi_0/j$ for $\varphi_0\in C_c^\infty(\mathcal O_{\rm cell})$. Since $\Div(j\mathbf v_{\rm cell})=0$, we have $\Div\mathbf v_{\rm cell}=-\mathbf v_{\rm cell}\cdot\nabla\log j$ and
\[
j\mathbf v_{\rm cell}\cdot\nabla(\varphi_0/j)=\Div(\mathbf v_{\rm cell}\varphi_0).
\]
Thus \eqref{eq:cube-weak} says $v_{\rm cell}^{h}\partial_hG+v_{\rm cell}^{\upsilon}\partial_{\upsilon}G+v_{\rm cell}^{z}\partial_zG=0$ in distributions. The middle derivative vanishes because $G$ is independent of $\upsilon$. Therefore
\begin{equation}\label{eq:cube-G-equation}
-2\pi hr(\upsilon)\cos(\pi z)\partial_hG
+2(2r(\upsilon)-1)\sin(\pi z)\partial_zG=0
\quad\text{in }\D'(\mathcal O_{\rm cell}).
\end{equation}

Write this as $r(\upsilon)R_1+R_0=0$, with distributions on $(a,b)\times(0,1)$ given by
\begin{equation}\label{eq:cube-AB}
\begin{aligned}
R_1&=-2\pi h\cos(\pi z)\partial_hG+4\sin(\pi z)\partial_zG,\\
R_0&=-2\sin(\pi z)\partial_zG.
\end{aligned}
\end{equation}
Choose $\chi_1,\chi_2\in C_c^\infty(J)$ with integral one and
\begin{equation}\label{eq:cube-r-averages}
r_1:=\int_Jr(\upsilon)\chi_1(\upsilon)\,d\upsilon\neq
r_2:=\int_Jr(\upsilon)\chi_2(\upsilon)\,d\upsilon.
\end{equation}
Such bumps exist near points with different $r$ values because $r$ is strictly decreasing on $J$. Testing with $\varphi_0(h,z)\chi_\ell(\upsilon)$ gives
\[
r_\ell\ip{R_1}{\varphi_0}+\ip{R_0}{\varphi_0}=0,\qquad\ell=1,2.
\]
Since $r_1-r_2\neq0$, subtraction gives $\ip{R_1}{\varphi_0}=0$ for every test $\varphi_0$, hence $R_1=0$; substitution gives $R_0=0$.

Multiplication by the smooth reciprocal of $\sin(\pi z)>0$ on compact subsets of $(0,1)$ shows that $R_0=0$ implies $\partial_zG=0$. The distributional independence-of-a-variable argument used in the planar proof gives $G(h,z)=G_0(h)$ on this product region. Substitution in $R_1=0$ yields $h\cos(\pi z)\partial_hG_0=0$. Choose a nonnegative smooth test $\chi_z(z)$ supported where the cosine has a fixed nonzero sign, so $\int\chi_z(z)\cos(\pi z)\,dz\neq0$. Testing with $\varphi(h)\chi_z(z)$ shows that $h\partial_hG_0=0$ as a distribution on $(a,b)$. Since $h\geq a>0$, division by $h$ gives $\partial_hG_0=0$. Thus $G$ is constant on $(a,b)\times(0,1)$. The interval $(a,b)$ was arbitrary. Overlapping intervals cover the connected set $0<h<1$ and identify all constants. Equation~\eqref{eq:cube-G} therefore gives a single constant almost everywhere on the cube. Constants are invariant under both fields, proving \eqref{hyp:H2}.
\end{proof}

\subsection{Further reference geometries}
\subsubsection{Reference pairs by volume-preserving conjugacy}
The streamlines need not have the trigonometric geometry of \eqref{eq:square-fields}. Let $w_1,w_2$ be an admissible pair on $\Om$, let $\Psi_{\rm ref}$ be a smooth volume-preserving diffeomorphism of $\R^d$ mapping $\Om$ onto itself, and let $a_1,a_2>0$. The ambient smoothness assumption ensures bounded derivatives of $\Psi_{\rm ref}$ and $\Psi_{\rm ref}^{-1}$ on neighborhoods of the compact closure. In particular their restrictions to $\Om$ are bi-Lipschitz. Define
\begin{equation}\label{eq:reference-pullback}
\wt w_i(x)=a_i[D\Psi_{\rm ref}(x)]^{-1}w_i(\Psi_{\rm ref}(x)),\qquad i=1,2.
\end{equation}
These fields are Lipschitz, incompressible, and domain-preserving. For smooth original fields they are smooth. On domains where a boundary normal is defined, the transformed fields are tangent to the boundary.

If $U\theta=\theta\circ \Psi_{\rm ref}$, then $U$ is unitary on $L^2$ and bounded with bounded inverse on $X$. The transport and projection identities are
\begin{equation}\label{eq:reference-conjugacy}
\wt S_i(s)=US_i(a_is)U^{-1},\qquad
\wt P_i=UP_iU^{-1},\qquad\wt{\mathcal{I}}_i=U\mathcal{I}_i.
\end{equation}
To verify the transport identity, differentiate $\Psi_{\rm ref}^{-1}\circ\Phi_i^{a_is}\circ \Psi_{\rm ref}$ in $s$. Its velocity is precisely \eqref{eq:reference-pullback}. This conjugated flow preserves the domain and volume. The scalar identity in \eqref{eq:reference-conjugacy} follows by inverse composition. Its fixed space is $U\mathcal{I}_i$, and unitarity transfers the orthogonal projection. Moreover $\ip{Uf}{\varphi}=\ip f{\varphi\circ \Psi_{\rm ref}^{-1}}$, so the Sobolev chain rule and volume preservation bound $U$ on $X$. The same argument applies to $U^{-1}$. Therefore
\[
\norm{(\wt S_i(s)-\wt P_i)f}_X
\leq\norm U_{X\to X}\norm{(S_i(a_is)-P_i)U^{-1}f}_X\longrightarrow0.
\]
Finally, $\wt{\mathcal{I}}_1\cap\wt{\mathcal{I}}_2=U(\mathcal{I}_1\cap \mathcal{I}_2)=U\Span\{1\}=\Span\{1\}$, proving preservation of both hypotheses. Smooth area-preserving deformations of the square cellular pair yield infinitely many admissible geometries. Examples of $\Psi_{\rm ref}$ are time-one maps of smooth divergence-free fields compactly supported in the interior of the square. These maps equal the identity outside a compact subset and satisfy the ambient hypotheses above.

\section*{Declaration of generative AI and AI-assisted technologies
in the writing process}
During the preparation of this manuscript, the author used ChatGPT (OpenAI) to assist with exposition, manuscript organization, LaTeX editing, literature searches, and the review of mathematical arguments. The author reviewed and revised the AI-assisted material and takes full responsibility for the mathematical correctness, accuracy of references, and final content of the manuscript.

\end{document}